\documentclass[a4paper,11pt,reqno]{amsart}

\usepackage[utf8]{inputenc}
\usepackage[margin=1in]{geometry}
\usepackage{setspace}
\usepackage{amsmath, amssymb, amsmath, amsthm}      
\usepackage{xcolor}
\usepackage{xargs}
\usepackage{todonotes}

\usepackage{hyperref}
\hypersetup{colorlinks,
	linkcolor={green!20!black},
	citecolor={blue!80!black},
	urlcolor={black}}

\usepackage{mathtools}
\mathtoolsset{showonlyrefs}

\usepackage{array}
\usepackage{enumitem}

\usepackage{etoolbox}
\apptocmd{\thebibliography}{\setlength{\itemsep}{0.2em}}{}{}

\usepackage{amsmath}
\usepackage{tkz-euclide}
\usetikzlibrary{arrows.meta}

\colorlet{HillInk}{black!80!white}   
\colorlet{HillLine}{black!45!white}  
\colorlet{HillEdge}{black!80!white}  
\colorlet{HillRegion}{teal!85!black}  
\colorlet{HillWash}{teal!30!yellow}    
\colorlet{HillInflow}{orange!70!black}    
\colorlet{HillOutflow}{blue!90!black} 

\newcommandx{\jow}[2][1=]{\todo[linecolor=orange,backgroundcolor=orange!25,bordercolor=orange,#1]{#2}}
\newcommandx{\mateus}[2][1=]{\todo[linecolor=blue,backgroundcolor=blue!25,bordercolor=blue,#1]{#2}}

\theoremstyle{plain}
\newtheorem{theorem}{Theorem}[section]
\newtheorem{proposition}[theorem]{Proposition}
\newtheorem{lemma}[theorem]{Lemma}

\theoremstyle{definition}

\theoremstyle{remark}
\newtheorem{remark}[theorem]{Remark}

\numberwithin{equation}{section}

\date{}
\title[Exponential growth of the vorticity maximum]{Exponential growth of the vorticity maximum in axisymmetric Euler flows without swirl}

	\author{Khakim Egamberganov}
	\address{Department of Mathematics, National University of Singapore, Block S17, 10 Lower Kent Ridge Road, Singapore, 119076, Singapore.}
	\email{k.egamberganov@u.nus.edu}
		
\begin{document}
	
\begin{abstract}
For the 3D axisymmetric Euler equations without swirl, we construct an initial datum whose unique global solutions exhibits exponential-in-time growth of the vorticity maximum $\|\omega (\cdot,t)\|_{L^{\infty}}$, thereby showing the sharpness of the exponential time dependence in Danchin's upper bound (Uspekhi Mat. Nauk 62(3(375)):73--94, 2007). Our initial vorticity $\omega_0$ is nonnegative, bounded, and compactly supported, with relative vorticity $\omega_0/r \in L^p(\mathbb{R}^3)$ for every $1\le p<\infty$. To construct such a datum, we perturb Hill's vortex near its front pole, where persistent radial stretching amplifies the vorticity. As a byproduct, the same mechanism yields a smooth global solution with exponential growth of the relative vorticity gradient. 
\end{abstract} 

\maketitle



	\renewcommand{\thefootnote}{\fnsymbol{footnote}}
	\footnotetext{\scriptsize \emph{2020 AMS Mathematics Subject Classification:} 35Q31, 76B47, 35B40}
	\footnotetext{\scriptsize \emph{Keywords: Axisymmetric Euler flows without swirl; vortex stretching; exponential vorticity growth; relative vorticity; Biot--Savart law; Hill's spherical vortex} }

\vspace{-0.7cm}

\section{Introduction}

Consider the three-dimensional incompressible Euler equations, which govern the motion of inviscid fluids: the vorticity evolution is given by
\begin{equation} \label{eq:3D_Euler}
\partial_t \omega + u\cdot\nabla\omega = \omega\cdot\nabla u, \qquad \omega(\cdot, 0) = \omega_0,
\end{equation}
with the velocity recovered through the Biot--Savart law $u=\nabla \times (-\Delta)^{-1}\omega$. Here, $u(x,t)$ denotes the divergence-free velocity field, and $\omega = \nabla \times u$ is the corresponding vorticity field, with $x\in \mathbb{R}^3$ and $t\ge 0$. The vortex stretching term $\omega \cdot \nabla u$, which is absent in two-dimensional flows, can amplify the vorticity along particle trajectories in this case, and it is a primary source for finite-time singularity formation. Therefore, the vorticity maximum $\|\omega (\cdot,t)\|_{L^{\infty}}$ is central to the continuation of classical solutions, as described by Beale--Kato--Majda criterion \cite{BKM84}. Even in globally well-posed classes, determining its long-time growth rates is an interesting problem.

In this paper, we focus on the \textit{axisymmetric Euler flows without swirl}: in the cylindrical coordinates $(r,\theta,z)$, the velocity field takes the form
\[
u = u^r(r,z,t) e_r + u^z(r,z,t) e_z,
\]
and the vorticity field becomes purely swirl
\[
\omega = \omega^\theta(r,z,t) e_\theta, \qquad \omega^\theta = -\partial_z u^r + \partial_r u^z. 
\]
Here, for $x=(x_1,x_2,x_3) \in \mathbb{R}^3$ we note that $x_1=r\cos \theta$, $x_2 = r\sin \theta$, $x_3=z$, with  $r=\sqrt{x_1^2+x_2^2}$, and $(e_r, e_{\theta}, e_z)$ are the cylindrical unit vectors. Under these symmetries, \eqref{eq:3D_Euler} reduce to the scalar equation 
\begin{equation} \label{eq:axi_Euler}
\partial_t \omega^{\theta} + (u^r \partial_r + u^z \partial_z) \omega^{\theta} = \frac{u^r}{r}\omega^{\theta}, \qquad \omega^{\theta}(\cdot,0) = \omega_0^{\theta},
\end{equation} 
while the axisymmetric Biot--Savart law also simplifies to $u=\mathcal{K}[\omega^{\theta}/r]$, with the precise expressions given in Section 2. 
For the derivations, we refer to \cite[\S2.3.3]{MB}.

From now on, we write $\omega$ for $\omega^{\theta}$ and regard $\omega$, $u^r$, $u^z$ as scalar functions on the half-plane $\Pi := \{(r,z) \, : \, r\ge 0, \, z\in \mathbb{R}\}$ and as axisymmetric functions on $\mathbb{R}^3$. Then, \eqref{eq:axi_Euler} can be viewed as a transport equation for $\omega/r$, 
\begin{equation} \label{eq:axi_transport}
\partial_t \Bigl(\frac{\omega}{r}\Bigr) + u \cdot \nabla_{(r,z)} \Bigl(\frac{\omega}{r}\Bigr) = 0,
\end{equation}
where $\nabla_{(r,z)}:=(\partial_r, \partial_z)$. Thus, the quantity $\xi:=\omega/r$, called the \textit{relative vorticity}, is conserved along particle trajectories. Moreover, its $L^p(\mathbb{R}^3)$ norms for $1\le p\le \infty$ (more generally, Lorentz norms $L^{p,q}(\mathbb{R}^3)$) are conserved in time whenever they are finite initially.

\subsection{Main result}
A starting point for our analysis is Danchin's result \cite{Danchin07}, which establishes global well-posedness of axisymmetric Euler equations without swirl for initial data satisfying
\begin{equation} \label{eq:danchin}
\omega_0 \in L^{3,1}(\mathbb{R}^3)\cap L^\infty (\mathbb{R}^3), \qquad \frac{\omega_0}{r} \in L^{3,1}(\mathbb{R}^3).
\end{equation}
The above class is sharp in the sense that one cannot replace $L^{3,1}$ by $L^{3,q}$ for any $q>1$; see \cite{KJ22, BCh1}. We provide a broader review of well-posedness and global regularity results later. 

In the same paper \cite{Danchin07}, Danchin proves the exponential upper bound 
\begin{equation} \label{eq:exp_ub}
\|\omega (\cdot,t)\|_{L^{\infty}(\mathbb{R}^3)} \le \|\omega_0\|_{L^{\infty}(\mathbb{R}^3)} e^{C \bigl\| \frac{\omega_0}{r} \bigr\|_{L^{3,1}(\mathbb{R}^3)} t} \qquad \text{for all } \, t\ge 0,
\end{equation}
where $C>0$ is an absolute constant. Our main result shows that exponential-in-time dependence is sharp. Namely, we construct an initial datum satisfying \eqref{eq:danchin} (in fact, belongs to a smaller class), so that the vorticity maximum grows at least exponentially in time. 

\begin{theorem} \label{thm:exp_lb}
There exists a non-negative, compactly supported initial vorticity $\omega_0\in L^{\infty}(\mathbb{R}^3)$ with
\begin{equation} \label{eq:init_rv}
\frac{\omega_0}{r} \in L^p (\mathbb{R}^3) \, \, \text{ for every } \, 1\le p<\infty,
\end{equation}
such that the corresponding unique global solution $\omega(\cdot, t)$ of \eqref{eq:axi_Euler} satisfies 
\begin{equation} \label{eq:exp_lb}
\|\omega(\cdot,t)\|_{L^{\infty}(\mathbb{R}^3)} \ge c_1 e^{c_0t} \qquad \text{for all } \, t\ge 0,
\end{equation}
where $c_1,c_0>0$ are absolute constants.
\end{theorem}



\begin{remark} \label{rmk:exp_lb}
For every fixed $3<p<\infty$, we can also construct a non-negative, compactly supported $\omega_0\in L^{\infty}(\mathbb{R}^3)$ such that $\omega_0/r \in L^1(\mathbb{R}^3) \cap L^p (\mathbb{R}^3)$ and $\omega_0/r \not\in L^q(\mathbb{R}^3)$ for any $q>p$. Then the corresponding global solution satisfies
\begin{equation} \label{eq:exp_lb1}
\|\omega(\cdot,t)\|_{L^{\infty}(\mathbb{R}^3)} \ge c_1 e^{c_0t/p} \qquad \text{for all } \, t\ge 0,
\end{equation}
where $c_1,c_0>0$ are absolute constants. We briefly discuss this case in the proof of Theorem~\ref{thm:exp_lb}.
\end{remark}

\begin{remark} \label{rmk:bd_case}
Although the initial relative vorticity in Theorem~\ref{thm:exp_lb} belongs to every finite $L^p$ space, its unboundedness is essential for \eqref{eq:exp_lb}. Indeed, for compactly supported initial vorticity with $\omega_0/r \in L^{\infty}(\mathbb{R}^3)$, the vorticity maximum can grow at most $t^{4/3}$, as conjectured by Childress~\cite{Chs2} and proved by Lim--Jeong~\cite{LJ25}. Even when $\omega_0$ is unbounded and satisfies \eqref{eq:init_rv}, the vorticity maximum may grow at most subexponentially in time, under the additional assumptions of \cite[Theorem 2.2]{E26} controlling $\omega_0/r$ near the axis by a prescribed profile. 
\end{remark}

Note that any initial datum satisfying the assumptions of Theorem~\ref{thm:exp_lb} (or Remark~\ref{rmk:exp_lb}) lies in Danchin's class \eqref{eq:danchin}, therefore it generates a unique global solution of \eqref{eq:axi_Euler}. Since $\omega/r$ is transported by the flow, $\omega/r$ (and $\omega$) remains non-negative and compactly supported for all time. The same initial datum also satisfies the assumptions of \cite[Proposition 2.1]{E26} for each $3<p<\infty$. Indeed, \eqref{eq:init_rv} implies $\omega_0/r \in L^1(\mathbb{R}^3) \cap L^p(\mathbb{R}^3)$ for each $3<p<\infty$, and the boundedness with compact support property yields $\omega_0\in L^1(\mathbb{R}^3) \cap L^{\infty}(\mathbb{R}^3)$ and $\int_{\mathbb{R}^3} r|\omega_0| \, dx <\infty$. The finite energy $u_0\in L^2(\mathbb{R}^3)$ also follows by Hardy--Littlewood--Sobolev inequality, for example, see \cite[Lemma 3.4]{Ch21}. Thus, we have the Proposition 2.1 of \cite{E26}, which gives polynomial-in-time upper bounds for $\|\omega(\cdot,t)\|_{L^p}$ when $3<p<\infty$; similar polynomial bounds can be deduced for $1\le p\le 3$ using H\"{o}lder's inequality. Hence every finite $L^p$ norm of the vorticity grows at most polynomially, while our theorem says that its $L^{\infty}$ norm can grow at least exponentially.


\subsection{Literature review and related works}

\subsubsection{Well-posedness}
Global regularity for the 3D axisymmetric Euler equations without swirl goes back to Ukhovskii--Yudovich \cite{UY68}, who established global existence and uniqueness for \eqref{eq:axi_Euler} under the finite energy and $\omega_0, \, \omega_0/r \in L^{2}\cap L^{\infty} (\mathbb{R}^3)$ assumptions. 
Further refinements were obtained by Majda \cite{M86}, Saint Raymond~\cite{S-R94}, and Shirota--Yanagisawa~\cite{ShYa94}, with the latter proving global well-posedness for $u_0\in H^{s}(\mathbb{R}^3)$ with $s>5/2$, the same Sobolev threshold as in the local well-posedness theory. The result we primarily rely on in this paper is due to Danchin \cite{Danchin07}, who established global well-posedness under the assumptions \eqref{eq:danchin}, purely on the initial vorticity and relative vorticity (in the spirit of Yudovich's celebrated theorem for the 2D Euler equations \cite{Yud63}). Abidi--Hmidi--Keraani~\cite{AHK2010} later obtained global regularity in the critical Besov spaces for $u_0\in B_{p,1}^{1+3/p}(\mathbb{R}^3)$ and $\omega_0/r \in L^{3,1}(\mathbb{R}^3)$.


The assumption $\omega_0/r\in L^{3,1}(\mathbb{R}^3)$ in Danchin's class \eqref{eq:danchin} is sharp with respect to the the second Lorentz exponent; namely, $L^{3,1}$ cannot be replaced by $L^{3,q}$ for any $q>1$. Kim--Jeong~\cite{KJ22} first showed that there exists large $q_0<\infty$ such that norm inflation of the vorticity maximum occurs for some compactly supported $\omega_0\in L^{\infty}(\mathbb{R}^3)$ with $\omega_0/r \in L^{3,q}(\mathbb{R}^3)$ for $q\in (q_0,\infty]$. Recently, Bang--Cheskidov~\cite{BCh1} closed the gap by proving such norm inflation for every $q>1$.

Outside Danchin's class, sufficiently singular relative vorticity near the axis can lead to finite-time blow-up, with $\alpha=1/3$ being the critical H\"{o}lder exponent. Indeed, for $\alpha>1/3$, any compactly supported $C^{\alpha}$ initial vorticity satisfies   \eqref{eq:danchin}, thereby yielding global regularity. At the endpoint $\alpha=1/3$, global regularity follows from Shao--Wei--Zhang~\cite[Theorem 1.2]{SWZ1}. Below this threshold, i.e., for $0<\alpha<1/3$, finite-time singularity formation for \eqref{eq:axi_Euler} has been established: first for small $\alpha>0$ by Elgindi \cite{El}, Elgindi--Ghoul--Masmoudi~\cite{ElGM}, C\'{o}rdoba--Mart\'{i}nez-Zoroa--Zheng~\cite{CMZ}, and recently for the entire range by Shkoller~\cite{Shkoller}, Chen~\cite{JChen1, JChen2}, Shao--Wei--Zhang--Zhang~\cite{SWZ2} using different methods. See also Bang--Cheskidov~\cite{BCh2}, who constructed a single compactly supported initial vorticity belonging to $C^{\alpha}$ for every $0<\alpha<1/3$ that blows up in finite time. Related results in other settings can be found in \cite{CM23, CH25, AB26, OAI26E}. We refer to \cite[Tables~1 \& 2]{BCh2} for a comparison of recent blow-up constructions and to \cite{DrEl_sum} for a broader survey of singularity formation in the incompressible Euler equations.

\subsubsection{Vorticity growth}
Even in classes where \eqref{eq:axi_Euler} is globally well-posed, it is natural to ask how fast the vorticity can grow. In the class \eqref{eq:danchin}, Danchin~\cite{Danchin07} established the exponential upper bound \eqref{eq:exp_ub}, which is restated here as
\[
\|\omega(\cdot,t)\|_{L^{\infty}(\mathbb{R}^3)} \le C_1 e^{C_0t}.
\]
This bound applies to every subclass of \eqref{eq:danchin}, including the class considered in Theorem~\ref{thm:exp_lb}, where we show that the exponential growth can indeed occur. However, as recalled in Remark~\ref{rmk:bd_case}, the vorticity maximum grows at most like $t^{4/3}$ in a more restrictive class of compactly supported initial vorticities with $\omega_0/r\in L^{\infty}$; under additional hypotheses, one can relax the compact support assumption while retaining $\omega_0/r \in L^{\infty}$ (see, for example, \cite{SWZ1, EY25}).


Before reviewing the results for bounded relative vorticity, let us point out how the growth mechanism differs between the bounded and unbounded cases. Since $\omega/r$ is conserved along particle trajectories, any particle trajectory $(r(t),z(t))$ starting from $(r_0,z_0)$ with $r_0>0$ satisfies
\[
\omega (r(t),z(t),t) = \omega_0(r_0,z_0) \, \frac{r(t)}{r_0}.
\]
If $\omega_0/r \in L^{\infty}$, then $|\omega(r(t),z(t),t)| \le r(t) \|\omega_0/r\|_{L^{\infty}}$. In particular, for every $\rho>0$, 
\[
\|\omega (\cdot,t)\|_{L^{\infty}(\{r\le \rho\})} \le \rho \left\| \frac{\omega_0}{r} \right\|_{L^{\infty}}.
\]
Thus, the vorticity maximum can grow to infinity only if particles carrying nonzero relative vorticity reach arbitrarily large distances from the symmetry axis. For example, for a patch-type data with $|\omega_0/r|\sim 1$, we get $|\omega (r,z,t)| \sim r$ on the transported patch, so the radius growth is directly related to the vorticity growth. When the initial relative vorticity is unbounded, i.e., $\omega_0/r \not\in L^{\infty}$, large vorticity growth can already happen within a bounded region near the axis. For example, fix a small radius $\rho>0$: if particles starting arbitrarily close to the axis carry arbitrarily large relative vorticity and reach $r=\rho$ at later times, then their vorticity becomes amplified by the factor $\rho/r_0$ and therefore arbitrarily large at this fixed radius. This is the mechanism we use in this paper.  
 


\medskip 

\noindent \textbf{Bounded relative vorticity.} In the bounded relative vorticity case, the radial expansion can be seen in the \textit{head-on-collision} of two anti-parallel vortex rings, which expand as they approach each other, e.g., see \cite[Section 5.2]{ShL92} and the references therein. Childress used a variational approach to find the arrangement of vorticity that maximizes the outward velocity of a core ring subject to a constraint on the support volume or kinetic energy, calling the resulting configuration a \textit{cocoon}. In particular, Childress rigorously proved a $t^{2}$ upper bound for the vorticity maximum in \cite{Chs1}, and later in \cite{Chs2}, he also conjectured that the optimal growth rate would be $t^{4/3}$. Supporting numerical evidence for this rate comes provided by Childress--Gilbert--Valiant~\cite{ChGilV}, who called the structure an  \textit{eroding dipole}; here, the erosion refers to the loss of volume from the leading cores. Also refer to \cite{ChGil}, for a related model. 
The same scaling predicts $t^2$ growth of the radial moment and $t^{1/3}$ growth of the radial velocity maximum. For further discussion on this and the related literature, see \cite[Subsection~1.3]{LJ25} and \cite[Figure 1]{EY25}. 


The conjectured rate $t^{4/3}$ was proved by Lim--Jeong~\cite{LJ25} as an upper bound for compactly supported initial vorticities with $\omega_0/r \in L^{\infty}$. Shao--Wei--Zhang~\cite{SWZ1} removed the compact support assumption under $u_0\in L^2\cap C^{1,{\alpha}}$ and $\omega_0, \omega_0/r \in L^{\infty}$ (see also \cite[Theorem 1.1]{EY25} for a later proof of the same upper bound under different hypotheses). 
These upper bounds hold for more general data, without any sign condition. 

On the lower bound side, the known results exploit the sign and symmetry conditions associated with approaching anti-parallel vortex rings. Most of these works first establish the growth of the radial moment and then use it to derive lower bounds for the vorticity maximum for patch-type solutions. In particular, Choi--Jeong~\cite{ChJ25} proved a $t^{2/15-}$ lower bound for the radial moment by establishing monotonicity of the radial and vertical moments. This was subsequently improved by Gustafson--Miller--Tsai~\cite{GMT} to $t^{3/4-}$, and later by Egamberganov--Yao~\cite{EY25} to $t/\log(2+t)$. For suitable patch-type data, taking the square root of each radial moment lower bound gives a corresponding lower bound for the vorticity maximum. Recently, Cao--Fan--Qin~\cite{CFQ} obtained a $t^{3/2-}$ (up to a logarithmic loss) lower bound for the radial moment, thereby yielding $t^{3/4-}$ growth of the vorticity maximum for suitable patches. They also proved linear growth of the vorticity maximum for these patches on an arbitrarily large portion of every sufficiently large dyadic interval. The works \cite{EY25, CFQ} also establish lower bounds for the growth of smooth solutions. Very recently, del Pino--Juneman--Musso--Wei~\cite{DJMW26} constructed anti-parallel vortex patches such that the vorticity maximum grows at the optimal rate $t^{4/3}$.

\medskip 

\noindent \textbf{Unbounded relative vorticity.} 
Apart from the general exponential upper bound \eqref{eq:exp_ub}, which holds throughout Danchin's class \eqref{eq:danchin}, few previous results address the long-time growth of the vorticity maximum when the relative vorticity is unbounded. Very recently, Egamberganov~\cite[Theorem 2.2]{E26} obtained profile-dependent upper bounds when the initial relative vorticity near the axis is controlled pointwisely by $\Phi(\log \frac{1}{r})$, for some suitable subexponential profile function $\Phi$. For example, $\Phi(s)=(1+s)^k$ gives an upper bound $(1+t)^{4/3+k} (\log (2+t))^{2k/3}$. 

Another result from the same paper gives a subexponential upper bound for compactly supported initial vorticity with odd-symmetry and relative vorticity satisfying $\omega_0/r \in L^1\cap L^p$ for some fixed $3<p<\infty$ (see \cite[Theorem 2.4]{E26}). In other words, the previously considered head-on-collision of anti-parallel vortex rings, which produces fast growth in the bounded relative vorticity case, cannot give exponential growth in this unbounded relative vorticity class.  To achieve exponential lower bound in this setting, we therefore consider a single-signed initial datum in our Theorem~\ref{thm:exp_lb}. 



\subsubsection{Hill's spherical vortex and its stability}
As our construction uses a perturbation of Hill's vortex, we briefly recall the relevant results. 
Hill's spherical vortex is an explicit travelling wave solution of the axisymmetric Euler equations without swirl, introduced by Hill \cite{Hill}. Its initial relative vorticity is simply given by $\xi_H = \textbf{1}_{B_1}$, where $B_1$ is the unit ball centered at the origin, and the vortex translates along the axis at the constant speed $W=2/15$. Explicit expressions for the vortex and its velocity components are provided later in Subsection~\ref{subsec:Hill}.

The orbital stability of Hill's vortex, established by Choi~\cite{Ch21}, is central to our construction. It roughly states that for non-negative initial data satisfying the hypotheses of the stability theorem (Theorem 1.2 in \cite{Ch21}), if $\xi_0$ is sufficiently close to $\xi_H$ in $L^1\cap L^2$ and in axial impulse, then $\xi(\cdot,t)$ remains close in the same norms to an axial translation $\xi_H^{\tau (t)}(r,z):=\xi_H(r,z-\tau(t))$ for all $t\ge 0$; the precise version used in our analysis is stated in Theorem~\ref{thm:stability}. 
Choi--Jeong~\cite{ChJ_fil} further tracked the position of the translated vortex, using a bootstrap argument along particle trajectories to bound the deviation of $\tau(t)$ from $Wt$ (see Remark~\ref{rmk:location_tau}). Their Corollary 1.3 is also relevant to our construction, which uses radial stretching near the front pole of Hill's vortex to achieve finite-time exponential growth of $\|\omega\|_{L^{\infty}}$. Moreover, their initial data have bounded relative vorticity, for which any unbounded growth of vorticity maximum requires vorticity to escape to arbitrarily large distances from the axis. Here, we use the same mechanism to obtain infinite-time exponential growth for a single initial datum with unbounded relative vorticity.

\subsection{Proof strategy}
Let us outline the main ideas behind the proof of Theorem~\ref{thm:exp_lb}. 

The first step is to observe the flow structure near the front pole Hill's vortex, denoted by $N(0,1)$ in the $rz$-half-plane.  In the moving frame with speed $W=2/15$, the point $N$ becomes a saddle (hyperbolic) point. In particular, the velocity components satisfy $u^r_H(0,1) = 0$, $u^z_H(0,1)-W=0$, and 
\[
\lim_{r\to 0} \frac{u^r_H}{r}(r,1) = \frac{1}{5}, \qquad \partial_z u^z_H (0,1) = -3W,
\]
Thus, the flow compresses in the axial direction and stretches in the radial direction. Using explicit velocity formulas, we then consider a rectangular (cylindrical in $\mathbb{R}^3$) neighbourhood of $N$,
\[ 
S_{\rho,h} := \{(r,z) \, : \, 0\le r \le \rho, \, 1-h \le z \le 1+h \},
\]
in which $u^r_H/r$ has a uniform positive lower bound and the flow in the moving frame points strictly inward on both axial boundaries. Here, $h$ can be taken arbitrarily within $(0,\frac{1}{10})$ and $\rho = \sqrt{h/4}$; see Lemma~\ref{lem:vel_est2}.

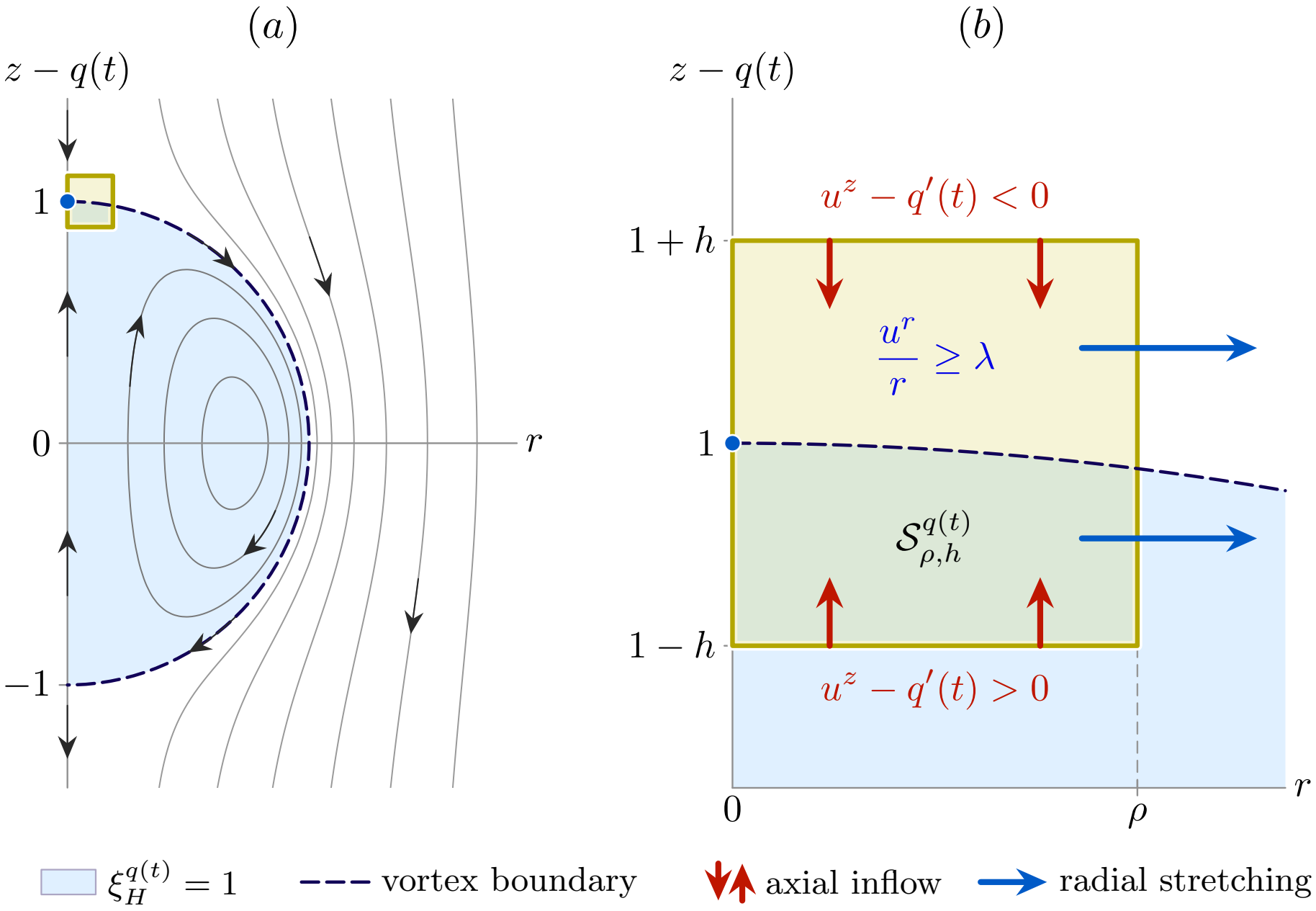
\begin{figure}[htbp]
\centering
\begin{tikzpicture}[
  x=1cm,y=1cm,font=\small,line cap=round,line join=round,
  every node/.style={text=black,inner sep=2pt},
  axis/.style={draw=black!43,line width=.45pt},
  guide/.style={draw=black!41,densely dashed,line width=.45pt},
  contour/.style={draw=black!53,line width=.37pt},
  boundary/.style={draw=hillEdge,line width=.85pt,
                   dash pattern=on 4.5pt off 2.10pt},
  region/.style={draw=hillFrame,line width=1.2pt,
                 fill=hillWindow,fill opacity=.16,
                 preaction={draw=white,fill=none,line width=2.55pt}},
  flow/.style={draw=black!84,line width=.40pt,
               -{Stealth[length=6.0pt,width=5.0pt]}},
  flux/.style={line width=1.55pt,-{Stealth[length=8.0pt,width=7.0pt]}},
  inward/.style={draw=hillIn,flux},
  outward/.style={draw=hillOut,flux},
  pole/.style={draw=white,fill=hillOut,line width=.5pt}
]
\colorlet{hillPatch}{blue!50!cyan!12!white}
\colorlet{hillEdge}{blue!68!violet!41!black}
\colorlet{hillFrame}{orange!70!green}
\colorlet{hillWindow}{hillFrame!72!yellow}
\colorlet{hillIn}{red!77!orange!75!black}
\colorlet{hillOut}{blue!55!cyan!78!black}

\def\hillUnit{2.22cm}
\def\boxWidth{.188}
\def\boxHeight{.106} 
\begin{scope}[x=\hillUnit,y=\hillUnit,
  declare function={
    hin(\k,\v)=sqrt((1+\k*cos(\v))/2);
    hradius(\a,\v)=sqrt(\a*\a+\v*\v);
    hout(\a,\v)=sqrt((\a*\a-1/\a)/(1-1/hradius(\a,\v)^3));
    haxial(\a,\v)=\v*sqrt(1+(hradius(\a,\v)^2+\a*hradius(\a,\v)+\a*\a)/
      (\a*(hradius(\a,\v)+\a)*(hradius(\a,\v)^3-1)));
  }]
  \fill[hillPatch] (0,1) arc[start angle=90,end angle=-90,radius=1] -- cycle;
  \begin{scope}
    \clip (0,-1.425) rectangle (1.77,1.425);
    \foreach \a in {1.033,1.094,1.186,1.320,1.490,1.695}{
      \draw[contour,black!40] plot[domain=1.5:-1.5,samples=55,variable=\v,smooth]
        ({hout(\a,\v)},{haxial(\a,\v)});
    }
    \foreach \a/\va/\vb in {1.186/.57/.37,1.490/-.45/-.65}{
      \draw[flow] plot[domain=\va:\vb,samples=6,variable=\v,smooth]
        ({hout(\a,\v)},{haxial(\a,\v)});
    }
  \end{scope}
  \foreach \k in {.38,.68,.875}{
    \draw[contour] plot[domain=360:5,samples=72,variable=\v,smooth cycle]
      ({hin(\k,\v)},{\k*sin(\v)/(2*hin(\k,\v))});
  }
  \foreach \k/\va/\vb in {.68/315/275,.875/172/158}{
    \draw[flow] plot[domain=\va:\vb,samples=8,variable=\v,smooth]
      ({hin(\k,\v)},{\k*sin(\v)/(2*hin(\k,\v))});
  }

  \draw[axis] (0,-1.425)--(0,1.425) node[above] {$z-q(t)$};
  \draw[axis] (0,0)--(1.86,0) node[right] {$r$};
  \foreach \s in {-1,0,1}{
    \draw[axis] (-.033,\s) node[left] {$\s$} -- (0,\s);
  }
  \draw[region] (0,{1-\boxHeight}) rectangle (\boxWidth,{1+\boxHeight});
  \draw[boundary] (0,1) arc[start angle=90,end angle=-90,radius=1];
  \foreach \angle in {60,-46}{
    \draw[flow] (\angle:1) arc[start angle=\angle,delta angle=-14,radius=1];
  }
  \foreach \from/\to in {1.376/1.165,.36/.63,-.63/-.36,-1.085/-1.306}{
    \draw[flow] (0,\from)--(0,\to);
  }
  \filldraw[pole] (0,1) circle[radius=2.15pt];
\end{scope}

\def\boxR{3.72}
\def\boxH{1.86}
\begin{scope}[shift={(6.11,0)}]
  \pgfmathsetmacro{\capLimit}{5.08/\boxR}
  \def\hillCap{plot[domain=0:\capLimit,variable=\v,samples=41,smooth]
    ({\boxR*\v},{-\boxH*\v*\v/(4*(1+sqrt(1-\v*\v/80)))})}
  \fill[hillPatch] \hillCap -- (5.08,-3.165) -- (0,-3.165) -- cycle;
  \draw[axis] (0,-3.165)--(0,3.165) node[above] {$z-q(t)$};
  \draw[axis] (0,-3.165)--(5.08,-3.165) node[right] {$r$};
  \foreach \y/\lab in {-\boxH/{1-h},0/{1},\boxH/{1+h}}{
    \draw[axis] (-.075,\y) node[left] {$\lab$} -- (0,\y);
  }
  \node[below] at (0,-3.165) {$0$};
  \draw[guide] (\boxR,-\boxH)--(\boxR,-3.165);
  \draw[axis] (\boxR,-3.095)--(\boxR,-3.235) node[below] {$\rho$};

  \draw[region] (0,-\boxH) rectangle (\boxR,\boxH);
  \draw[boundary] \hillCap;
  \filldraw[pole] (0,0) circle[radius=2.15pt];

  \foreach \f in {.24,.76}{
    \draw[inward] ({\f*\boxR},\boxH)--++(0,-.63);
    \draw[inward] ({\f*\boxR},-\boxH)--++(0,.63);
  }
  \foreach \f in {-.47,.47}{
    \draw[outward] ({\boxR-.51},{\f*\boxH})--++(1.61,0);
  }
  \node[above=4pt] at ({.5*\boxR},\boxH) {\textcolor{hillIn}{$\displaystyle u^z-q'(t)<0$}};
  \node[below=4pt] at ({.5*\boxR},-\boxH) {\textcolor{hillIn}{$\displaystyle u^z-q'(t)>0$}};
  \node at ({.5*\boxR},{-.47*\boxH}) {$\mathcal S_{\rho,h}^{q(t)}$};
  \node at ({.5*\boxR},{.43*\boxH}) {\textcolor{HillOutflow}{$\displaystyle \frac{u^r}{r}\geq\lambda$}};
\end{scope}

\node[font=\normalsize] at (1.89,3.82) {$(a)$};
\node[font=\normalsize] at (8.40,3.82) {$(b)$};

\begin{scope}[yshift=-4.03cm,font=\footnotesize]
  \filldraw[fill=hillPatch,draw=hillEdge!35!white,line width=.42pt]
    (-.24,-.114) rectangle (.26,.114);
  \node[right,inner sep=3pt] at (.26,0) {$\xi_H^{q(t)}=1$};
  \draw[boundary] (2.15,0)--(2.77,0);
  \node[right,inner sep=3pt] at (2.77,0) {vortex boundary};
  \draw[inward] (5.98,.17)--(5.98,-.17);
  \draw[inward] (6.20,-.17)--(6.20,.17);
  \node[right,inner sep=3pt] at (6.3,0) {axial inflow};
  \draw[outward] (8.39,0)--(9.00,0);
  \node[right,inner sep=3pt] at (9.00,0) {radial stretching};
\end{scope}
\end{tikzpicture}
\caption{Illustration in the $rz$-half-plane:
$(a)$ The translated Hill's vortex $\xi_H^{q(t)}$ and its streamlines in the moving frame. 
$(b)$ The persistent region $S_{\rho,h}^{q(t)}$ near the front pole showing that, in the moving frame, the flow points strictly inward on both axial boundaries, and radial stretching has a positive uniform lower bound throughout the region.}
\label{fig1}
\end{figure}

The next step is to use orbital stability to show that these properties persist under a small perturbation of Hill's vortex. To track the front pole and the axial boundaries of its moving neighbourhood, we construct an approximate differentiable translation $q(t)$ that stays close to the orbital translation $\tau(t)$ and the derivative $q'(t)$ stays close to $W$, where both errors can be made uniformly small by choosing $\varepsilon$ sufficiently small in the stability estimate; this will be carried out in Proposition~\ref{prop:qt}. 
Then, we apply velocity estimates to compare $u^r/r$ and $u^z$ with $u^{r,q(t)}_H/r$ and $u^{z,q(t)}_H$, respectively. These comparisons show that the flow in the moving frame points strictly inward along both axial boundaries and $u^r/r$ has a uniform positive lower bound throughout the translated neighbourhood $S_{\rho,h}^{q(t)}$. As illustrated in Figure~\ref{fig1}, we obtain 
\[
\frac{u^r}{r} \ge \lambda := \frac{1}{10}-h \quad \text{throughout } S_{\rho,h}^{q(t)},
\]
and 
\begin{align*}
u^z-q'(t) &< -\frac{h}{20} < 0 \quad \text{on } z=q(t)+1+h, \\
u^z-q'(t) &> \frac{h}{20}>0 \quad \text{on } z=q(t)+1-h.
\end{align*}

Finally, we choose the initial datum as $\xi_0 = \xi_H+\xi_{\Phi,\delta}$, where $\xi_{\Phi,\delta}$ is supported in a cusp-shaped region \[ \mathcal{C}_{\rho,\delta}:=\{(r,z) \, : \, 0\le r \le \rho, \, |z-1|\le \delta e^{-1/r} \}, \] with values given by the prescribed profile $\Phi (\log \frac{1}{r})$ for $r>0$ and extended by zero at $r=0$. Namely, taking $\Phi (s)= e^{s/2}$, we have $\xi_{\Phi,\delta}(r,z) = r^{-1/2}$ for $(r,z)\in \mathcal{C}_{\rho,\delta} \cap \{r>0\}$, which clearly is not in $L^{\infty}$. However, as the cusp shrinks exponentially toward the axis, one can check that $\xi_{\Phi,\delta}$ lies in every finite $L^p$. Choosing $\delta$ sufficiently small, we place $\mathcal{C}_{\rho,\delta}$ into the initial persistent region $S_{\rho,h}^{q(0)}$ and ensure the initial closeness for orbital stability. So the velocity estimates from the previous step apply to this datum. 

For our needs, tracking particle trajectories starting on the segment $\{0<r<\rho, \, z=1\}$ is sufficient: at any time $t$, we can find a particle starting on this segment, with initial radial position at most $\rho e^{-\lambda t}$, that reaches $r=\rho$ for the first time at $t$. The transport property of $\xi$ then yields 
\[
\|\omega(\cdot,t)\|_{L^{\infty}} \ge \rho \Phi (\log \tfrac{1}{a}).
\] 
Using the non-decreasing property of $\Phi$, we conclude the more general profile-dependent lower bound \eqref{eq:der7}.


\subsection{A complimentary result: exponential gradient growth}
As a byproduct of our mechanism, we also obtain the following gradient growth result.

\begin{theorem} \label{thm:gradient_growth}
There exists a smooth, non-negative, compactly supported initial datum $\omega_0$, such that for the corresponding global solution $\omega(\cdot,t)$, its relative vorticity $\xi :=\omega/r$ satisfies
\[
\left\| \partial_z \xi (\cdot,t) \right\|_{L^{\infty}(\mathbb{R}^3)} \ge c_3 e^{c_2 t} \qquad \text{for all } \, t\ge 0,
\]
where $c_3,c_2>0$ are absolute constants.
\end{theorem}

\begin{remark}
We prove the above lower bound on the axis. Denoting $a(z,t):=\partial_z \xi (0,z,t)$, our proof yields $\|a(\cdot,t)\|_{L^{\infty}} \ge c_3 e^{c_2t}$ for all $t\ge 0$. In fact, on the axis, $a(\cdot,t)$ can grow at most exponentially. Indeed, restricting \eqref{eq:axi_transport} to the axis and differentiating in $z$, 
\[
(\partial_t + u^z(0,z,t) \partial_z) a = -\partial_z u^z(0,z,t) a.
\]
By incompressibility, we have $\partial_z u^z (0,z,t) = -2 \left(\frac{u^r}{r}\right) (0,z,t)$, where the value of $u^r/r$ on the axis is defined by taking $r\to 0^{+}$ (see \eqref{eq:grad} for the explanation). Danchin's estimate \eqref{eq:Danchin_est} then gives $\|\partial_z u^z(0,\cdot,t)\|_{L^{\infty}} \le C \|\xi_0\|_{L^{3,1}}$. Integrating along axial trajectories and combining everything together, we obtain
\[
c_3 e^{c_2 t} \le \|a(\cdot,t)\|_{L^{\infty}} \le \|a(\cdot,0)\|_{L^{\infty}} e^{Ct \|\xi_0\|_{L^{3,1}}} \qquad \text{for all } \, t\ge 0.
\]

\end{remark}

The gradient growth of the transported quantity $\xi=\omega/r$ is interesting in its own right. In the 2D Euler equations, the analogous question for the vorticity gradient is a classical problem often referred to as \textit{small-scale creation}, and the optimal growth is known to be double exponential. The upper bound dates back to \cite{Yud63} (see also in the textbook \cite{MB}), while double-exponential lower bounds have been established in domains with boundaries in \cite{KS14, Xu16, Zl26} (see also \cite{CFQ_grad26} for the hemisphere).  For results on the whole-plane, see \cite{ChJ_2Dfil, JYZ25, CZ26}. For earlier works and other settings, we refer to the surveys \cite{Kis_sum, DrEl_sum}.

For the 3D axisymmetric Euler equations without swirl, few results are known. On bounded domains, especially $r$-compact ones,  the upper bound is known to be double exponential, which is due to Do \cite{Do19}. In the same paper, Do also constructed a solution that attains this growth near the boundary of the unit ball, away from the axis. In $\mathbb{R}^3$, the best known lower bound for the gradient of $\xi$ is $t^{1/2}$ due to Choi--Jeong \cite{ChJ_fil}, which was obtained using smooth, compactly supported perturbation of Hill's vortex. Our result improves the whole-space lower bound to exponential growth, with the growth occurring in $\partial_{z} \xi$ on the axis.

\subsection{Organization}

The rest of the paper is organized as follows. In Section~\ref{sec:pre}, we introduce the notation and conventions along with relevant background results on axisymmetric Euler flows without swirl, including the stability of Hill's vortex. Section~\ref{sec:main} contains the proof of the main theorem, i.e., Theorem~\ref{thm:exp_lb}. Lastly, in Section~\ref{sec:gradient}, we prove the exponential gradient growth result, namely Theorem~\ref{thm:gradient_growth}.

\section{Preliminaries} \label{sec:pre}

\subsection{Notation and conventions}

Throughout this paper, we use the following notation and conventions: 
\begin{itemize}
\item The $rz$-half-plane is denoted by 
\[
\Pi:=\{(r,z) \, : \, r\ge 0, \, z\in \mathbb{R}\}.
\]
For $(r,z), (\overline{r},\overline{z}) \in \Pi$, the (Euclidean) distance between them is denoted by 
\[
S(r,z;\overline{r},\overline{z}):=\sqrt{(r-\overline{r})^2+(z-\overline{z})^2}.
\]

\item Since the evolution of the vorticity field $\omega$ is completely determined by $\omega^{\theta}$, we simply re-denote $\omega^{\theta}$ by $\omega$, for convenience; similarly, $\omega_0$ means $\omega_0^{\theta}$. We refer to this scalar function of $(r,z)$ as the vorticity. Moreover, the velocity $u$ is understood as $u=(u^r,u^z)$, where $u^r$ is called radial component whereas $u^z$ is vertical component. 

\item The relative vorticity $\omega/r$ is also denoted by $\xi$, and we use both notations interchangeably. In particular, $\xi_0$ denotes $\omega_0/r$. Moreover, by the conservation of $\xi$ along the particle trajectories, we have the conserved $L^p$ norms: 
\[
A_p:= \|\xi\|_{L^p(\mathbb{R}^3)} = \|\xi_0\|_{L^p(\mathbb{R}^3)}. 
\]
\end{itemize}

\subsection{Axisymmetric Biot--Savart law} 

The axisymmetric Biot--Savart law has a very convenient representation using elliptic integrals. Namely, introducing 
\begin{equation*}
F(s) = \int_{0}^{\pi} \frac{\cos \theta}{(2(1-\cos \theta) + s)^{1/2}} \, d\theta, \qquad s>0,
\end{equation*}
we have the stream function
\begin{equation*}
\psi (r,z) = \frac{1}{2\pi} \iint_{\Pi} \sqrt{r\overline{r}} \, F\Bigl( \frac{S^2}{r\overline{r}} \Bigr) \, \omega(\overline{r},\overline{z}) \, d\overline{r} d\overline{z},
\end{equation*}
where $S$ simply stands for $S(r,z;\overline{r},\overline{z})$. 
Then, noting that $u = \frac{1}{r}\nabla^{\perp}_{(r,z)} \psi$ where $\nabla^{\perp} = (\partial_z,-\partial_r)$, we write $u=\mathcal{K}\bigl(\frac{\omega}{r}\bigr)$ and obtain the following expressions:
\begin{equation} \label{eq:u^r}
u^r (r,z) = \mathcal{K}_r\Bigl(\frac{\omega}{r}\Bigr) :=  \frac{1}{\pi r} \iint_{\Pi} \frac{z-\overline{z}}{\sqrt{r\overline{r}}} F' \Bigl( \frac{S^2}{r\overline{r}} \Bigr) \, \omega(\overline{r},\overline{z}) \, d\overline{r} d\overline{z},
\end{equation}
\begin{align} \label{eq:u^z}
\begin{split}
u^z (r,z) = \mathcal{K}_z\Bigl(\frac{\omega}{r}\Bigr) :&= - \frac{1}{\pi r} \iint_{\Pi} \sqrt{r \overline{r}} \left[ \frac{1}{4r} F \Bigl( \frac{S^2}{r\overline{r}} \Bigr) + \left( \frac{r-\overline{r}}{r\overline{r}} - \frac{S^2}{2r^2 \overline{r}} \right) F'\Bigl( \frac{S^2}{r\overline{r}} \Bigr) \right] \omega(\overline{r},\overline{z}) \, d\overline{r} d\overline{z} \\
&= - \frac{1}{\pi r} \iint_{\Pi} \sqrt{r\overline{r}} \left[ \frac{1}{4r} F^{*} \Bigl( \frac{S^2}{r\overline{r}} \Bigr) + \frac{r-\overline{r}}{r\overline{r}}  F'\Bigl( \frac{S^2}{r\overline{r}} \Bigr) \right] \omega(\overline{r},\overline{z}) \, d\overline{r} d\overline{z},
\end{split}
\end{align}
where $F^{*}(s):=F(s)-2sF'(s)$. Here, $\mathcal{K}_r, \, \mathcal{K}_z$ are linear integral operators, and we write $\mathcal{K} = (\mathcal{K}_r,\mathcal{K}_z)$. For the derivation of these formulas, the reader may refer to \cite{FeSv, Svnotes}.

Note that the functions $F$ (along with derivatives) and $F^{*}$ have several properties, including the strict sign and monotonicity on $s>0$. These properties have been well studied in previous works; see, for example, \cite{FeSv} for $F$ and its derivatives, and see \cite{ChJ25} for $F^{*}$. We also have the following universal inequality, which gathers all such properties into a single statement: for every integer $k\ge 0$ and all $s>0$,
\begin{equation} \label{eq:F_est_main}
0\le k(-1)^k F^{(k)}(s) < s(-1)^{k+1}F^{(k+1)}(s) < \Bigl( k+\frac{3}{2} \Bigr) (-1)^{k} F^{(k)}(s).
\end{equation}
An elementary proof can be found in \cite[Appendix A]{E26}. From this, we easily see that the functions $(-1)^kF^{(k)}$ and $F^{*}$ are strictly positive and strictly decreasing on $s>0$. Indeed, taking $k=0$ in \eqref{eq:F_est_main}, we get \[ 0< 2s(-F'(s))<3F(s), \] which gives $F(s)<F^{*}(s) <4F(s)$ for all $s>0$, i.e., $F^{*}$ and $F$ are comparable.

In addition to these properties, we have other useful comparisons that follow from the asymptotic behaviour of $F$ and its derivatives at the endpoints. Using the derivations in \cite[\S19]{Svnotes} (also see \cite[Lemma 2.7--2.8]{FeSv}), we can write 
\[
\begin{tabular}{@{}c@{\hspace{1.0cm}}c@{}}
\makebox[0.42\textwidth][c]{as $s\to 0^+$}
&
\makebox[0.42\textwidth][c]{as $s\to+\infty$}
\\[-6pt]
\rule{0.42\textwidth}{0.4pt}
&
\rule{0.42\textwidth}{0.4pt}
\\[6pt]
$\displaystyle F(s) = \frac{1}{2} \log \frac{1}{s} + \log 8 -2 + O(s\log s)$
&
$\displaystyle F(s) = \frac{\pi}{2 s^{3/2}} - \frac{3\pi}{2s^{5/2}}  + O(s^{-7/2})$
\\[9pt]
$\displaystyle -F'(s) = \frac{1}{2 s} + \frac{3}{32}\log s + O(1)$
&
$\displaystyle -F'(s) = \frac{3\pi}{4 s^{5/2}} - \frac{15\pi}{4s^{7/2}} + O (s^{-9/2})$
\\[9pt]
$\displaystyle F^{*}(s) = \frac{1}{2} \log \frac{1}{s} + \log 8 -1 + O(s\log s)$
&
$\displaystyle F^{*}(s) = \frac{2\pi}{s^{3/2}} + O(s^{-5/2})$.
\\[9pt]
\end{tabular}
\]
The monotonicity now yields the following comparisons: 
\begin{equation} \label{eq:F_com}
F(s) \sim \frac{\log(2+s^{-1})}{(1+s)^{3/2}}, \qquad -F'(s) \sim \frac{1}{s(1+s)^{3/2}}, \qquad F^{*}(s) \sim  \frac{\log(2+s^{-1})}{(1+s)^{3/2}}.
\end{equation}
One can also obtain similar comparisons for higher-order derivatives, but the above suffices for our arguments.


\subsection{Hill's spherical vortex} \label{subsec:Hill}
We frequently use $\xi$ to denote the relative vorticity $\omega/r$. 
The Hill's vortex is defined by \[ \xi_H (r,z) : = \textbf{1}_{B_1}(r,z), \qquad B_1:=\{(r,z)\in \Pi \, : \, r^2 +z^2 \le 1\}, \] and $B_1$ is called the core domain. It generates the travelling wave solution 
\[
\xi(r,z,t) = \xi_H (r,z-Wt), \quad W=\frac{2}{15},
\]
which uniquely solves \eqref{eq:axi_Euler} with initial data $\xi_0 = \xi_H$. The associated stream function profile is given by
\[
\psi_H (r,z) = \begin{cases} 
\displaystyle
\frac{Wr^2}{4} \bigl( 5-3(r^2+z^2) \bigr), \quad &\text{if } \, r^2+z^2\le 1, \\[6pt]
\displaystyle
\frac{W r^2}{2(r^2+z^2)^{3/2}}, \quad &\text{if } \, r^2+z^2>1.
\end{cases}
\]
The corresponding velocity components $u_H=(u_H^r, u_H^z)$ are
\begin{align} \label{eq:u^r_H}
u_H^r (r,z) = -\frac{\partial_z \psi_H}{r} = \begin{cases}
\displaystyle
\frac{3Wrz}{2}, \quad &\text{if } \, r^2+z^2\le 1, \\[6pt]
\displaystyle
\frac{3Wrz}{2(r^2+z^2)^{5/2}}, \quad  &\text{if } \, r^2+z^2>1,
\end{cases} 
\end{align}
and 
\begin{align} \label{eq:u^z_H}
u_H^z (r,z) = \frac{\partial_r \psi_H}{r} = \begin{cases}
\displaystyle
\frac{W}{2} \bigl( 5-6r^2-3z^2 \bigr), \quad &\text{if } \,r^2+z^2\le 1, \\[6pt]
\displaystyle
\frac{W (2z^2-r^2)}{2(r^2+z^2)^{5/2}}, \quad &\text{if } \, r^2+z^2>1.
\end{cases}
\end{align}
Using these profiles, we write the stream function and velocity of the travelling wave solution
\[
\psi (r,z,t) = \psi_H (r,z-Wt), \qquad u(r,z,t) = u_H(r,z-Wt).
\]
In the travelling frame, this becomes stationary under the relative velocity $U_H= (u^r_H,u^z_H-W)$.

The front pole $N:=(0,1)$ plays a crucial role in our analysis. It is a saddle point under the flow generated by $U_H$; namely, we have $u_H^r(0,1) = 0$, $u^z_H (0,1) -W = 0$, and 
\[ \lim_{r\to 0}\frac{u^r_H(r,1)}{r} = \frac{3W}{2} = \frac{1}{5}, \qquad \partial_z u_H^z(0,1) = -3W = -\frac{2}{5}.  \] 
So the flow near $N$ is compressing in the axial direction but stretching in the radial direction.

The following orbital (Lyapunov) stability result is due to Choi~\cite[Theorem 1.2]{Ch21}. For convenience, we formulate it using a translation function $\tau(t)$, as in \cite[Theorem B(I)]{ChJ_fil}. Although Choi's theorem is stated for bounded relative vorticities ($p=\infty$), the same argument extends directly to relative vorticities in $L^p$ for $3<p\le \infty$; see the remark following the theorem. 

\begin{theorem} \label{thm:stability}
Let $3<p\le \infty$. For any $\varepsilon>0$, there exists $\delta=\delta(\varepsilon)>0$ such that for any non-negative \[ \xi_0 \in L^{p}, \quad r\xi_0 \in L^{\infty}(\mathbb{R}^3) \] and \[ \|\xi_0-\xi_H\|_{L^1\cap L^2 (\mathbb{R}^3)} + \|r^2 (\xi_0-\xi_H)\|_{L^1(\mathbb{R}^3)} \le \delta, \] the corresponding unique global-in-time solution $\xi(t)$ of \eqref{eq:axi_Euler} satisfies 
\begin{equation} \label{eq:stability_m}
\| \xi(\cdot,t) - \xi_H(\cdot - \tau(t) e_z)\|_{L^1\cap L^2 (\mathbb{R}^3)} + \| r^2(\xi(\cdot,t) - \xi_H(\cdot - \tau(t) e_z))\|_{L^1(\mathbb{R}^3)} \le \varepsilon, \quad  t\ge 0
\end{equation}
for some translation function $\tau:[0,\infty) \to \mathbb{R}$ with $\tau (0) = 0$.
\end{theorem}


\begin{remark}
We keep the orbital stability estimate in the same norms as in Choi's original formulation \cite{Ch21}, relaxing only the assumption $\xi_0\in L^{\infty}$ to $\xi_0\in L^{p}$ for $3<p\le \infty$. In Choi's proof, the boundedness of $\xi_0$ is used solely to ensure global well-posedness and the conservation properties (see Remark~1.3 and Section~3.3 in \cite{Ch21}), which still hold under our assumptions. Indeed, the initial closeness implies $\xi_0 \in L^1\cap L^2$ and $r^2\xi_0 \in L^1$, which gives $r\xi_0 \in L^1$ by Cauchy--Schwarz inequality. Thus, $r\xi_0 \in L^1\cap L^{\infty}$ and $\xi_0\in L^1 \cap L^p$ for $3<p\le \infty$, implying the initial datum is in Danchin's class \eqref{eq:danchin} and guaranteeing the existence and uniqueness.

We also note a recent preprint by Abe--Woo~\cite{AW26}, which appeared during the preparation of this paper, that generalizes Choi's stability theorem to $L^q$ norms with ($1<q<\infty$) and vortex rings. In particular, setting $q=2$ in their Theorem~1.5(iv) immediately recovers the above stability result (see also Remark~1.6 therein).
\end{remark}

\begin{remark} \label{rmk:location_tau}
The above theorem does not say anything about the location of $\tau (t)$. However, using a dynamical bootstrap argument, Choi--Jeong \cite[Theorem B(II)]{ChJ_fil} proved the following location estimate: for all sufficiently small $\varepsilon>0$, 
\[
|\tau(t) - Wt| \le C \sqrt{\varepsilon} (t+1), \qquad t\ge 0,
\]
where the constant $C>0$ may depend on $\|\xi_0\|_{L^{\infty}}$, i.e., $\|\omega_0/r\|_{L^{\infty}}$. This dependence arises as they use the original Feng--\v{S}ver\'{a}k estimate \cite[(1.23)]{FeSv}. In our case, we can actually apply the forthcoming $L^p$ version of Feng--\v{S}ver\'{a}k estimate (see Lemma~\ref{lem:Lp_FeSv}) and obtain the same location estimate with a constant depending on $\|\omega_0/r\|_{L^p}$.
\end{remark}

Introducing a few more notations, we write $f^{\tau}:=f(\cdot - \tau e_z)$ to denote the translation of $f$ by $\tau e_z$. In particular, we frequently use $\xi_H^{\tau}$, $u_H^{r,\tau}$, $u_H^{z, \tau}$ for the translations of $\xi_H$, $u_H^r$, $u_H^z$. We end this subsection with the following elementary lemma.

\begin{lemma} \label{lem:elem}
Let $\xi_H^a$ and $\xi_H^b$ be two translation of Hill's vortex, where $a,b\in \mathbb{R}$. Then 
\begin{equation}
\|\xi_H^a - \xi_H^b\|_{L^1 (\mathbb{R}^3)} = \begin{cases}
 \displaystyle \frac{\pi |a-b|}{6}\bigl(12-|a-b|^2\bigr), \quad &\text{if} \, \, |a-b|\le 2, \\[6pt]
 \displaystyle \frac{8\pi}{3}, \qquad &\text{otherwise}.
\end{cases}
\end{equation}
\end{lemma}

\begin{proof}
Recall that $\xi_H^a = \xi_H(\cdot-a\textbf{e}_z) = \textbf{1}_{B(a)}$, where $B(a)$ is the unit ball centred at $r=0, \, z=a$. The desired identity then follows from the fact that 
\[
\|\xi_H^a - \xi_H^b\|_{L^1 (\mathbb{R}^3)} = 2 \bigl|B(a)\setminus B(b)\bigr|,
\]
where $|V|$ denotes the 3D volume of the set $V$. Indeed, if $|a-b|>2$, i.e., $B(a)\cap B(b) = \varnothing$, then $\bigl|B(a)\setminus B(b)\bigr| = \bigl| B(a)\bigr| = \frac{4\pi}{3}$. If $|a-b| \le 2$, one can use the spherical segment volume formula, which gives
\[
\bigl|B(a)\setminus B(b)\bigr| = \frac{\pi d}{3} \Bigl(3 - \frac{d^2}{4} \Bigr), \qquad \text{with } d:=|a-b|.
\]
\end{proof}

\section{An exponential lower bound on the vorticity maximum} \label{sec:main}

In this main section, we aim to prove Theorem~\ref{thm:exp_lb}. 
As noted earlier, the mechanism relies on the persistence of the hyperbolic structure near the front pole of Hill's vortex, where radial stretching amplifies the vorticity within a small fixed neighbourhood of the symmetry axis. Throughout the section, we use $\xi$ and $\omega/r$ interchangeably to denote the relative vorticity.


\subsection{Velocity estimates} 
Let us first state the velocity estimates needed later, involving the $L^p$ norm of the relative vorticity. For these results, we do not need $\xi$ (equivalently, $\omega$) to be non-negative.

\begin{lemma} \label{lem:Lp_strain}
Let $3<p\le \infty$. Assuming 
\[
\xi \in L^1\cap L^p (\mathbb{R}^3),
\]
let $u^r = \mathcal{K}_r \bigl(\xi\bigr) $ be given by \eqref{eq:u^r}.  Define the linear integral operator $\mathcal{K}_r'$ by 
\[ 
\mathcal{K}_r' \bigl(\xi\bigr) := \frac{1}{r}\mathcal{K}_r \bigl(\xi\bigr) = \frac{u^r}{r}, 
\] 
where the value at $r=0$ is understood in the limit sense as $r\to 0^{+}$. Then
\begin{equation} \label{eq:u^r_Danchin}
\left\| \mathcal{K}_r' \bigl(\xi \bigr) \right\|_{L^{\infty}(\mathbb{R}^3)} \le  C \Bigl( \frac{p}{p-3} \Bigr)^{\frac{2}{3}} \left\| \xi\right\|_{L^1(\mathbb{R}^3)}^{\frac{p-3}{3(p-1)}} \left\| \xi  \right\|_{L^p(\mathbb{R}^3)}^{\frac{2p}{3(p-1)}},
\end{equation}
where $C>0$ is an absolute constant.
\end{lemma}

This is a direct consequence of \cite[Lemma 2.2]{Danchin07}, which says 
\begin{equation} \label{eq:Danchin_est}
\left\| \frac{u^r}{r} \right\|_{L^{\infty}(\mathbb{R}^3)} \le  C \left\| \xi \right\|_{L^{3,1}(\mathbb{R}^3)}
\end{equation}
for some absolute constant $C>0$, and  the following classical $L^p$ interpolation
\begin{equation} \label{eq:interpolation}
\left\| \xi \right\|_{L^{3,1}(\mathbb{R}^3)} \le C \Bigl( \frac{p}{p-3} \Bigr)^{\frac{2}{3}} \left\| \xi \right\|_{L^1(\mathbb{R}^3)}^{\frac{p-3}{3(p-1)}} \left\| \xi \right\|_{L^p(\mathbb{R}^3)}^{\frac{2p}{3(p-1)}}.
\end{equation}
For completeness, we provide a proof of this interpolation inequality as it will be used later. 

\begin{proof}[Proof of Lemma~\ref{lem:Lp_strain}]
Let $\xi^{*}(s):=\{ \lambda \ge 0 \, : \, |\{x\in \mathbb{R}^3 \, : \, |\xi (x)| > \lambda\}| \le s \}$ be the decreasing rearrangement of $\xi$. We denote $A=\|\xi\|_{L^1}$ and $B=\|\xi\|_{L^p}$; all norms are understood over $\mathbb{R}^3$. 

By definition, we choose any $R>0$ and split the integral into two 
\begin{align*}
\|\xi \|_{L^{3,1}} = \int_0^{\infty} \left[ s^{1/3}\xi^{*}(s) \right] \, \frac{ds}{s} = \int_0^{R} s^{-2/3} \xi^{*}(s) \, ds + \int_{R}^{\infty} s^{-2/3} \xi^{*}(s) \, ds. 
\end{align*}
Applying H\"{o}lder's inequality for the first integral and simply using $s\ge R$ for the second integral, we obtain
\begin{align*}
\|\xi \|_{L^{3,1}} \le \Bigl(\frac{3(p-1)}{p-3}\Bigr)^{\frac{p-1}{p}} R^{\frac{p-3}{3p}} B + R^{-2/3} A.
\end{align*}
We may assume $\xi \not\equiv 0$ and optimize the right-hand side over $R$. Indeed, choosing 
\[ 
R = \frac{p-3}{3(p-1)} \Bigl(\frac{2p}{p-3} AB^{-1}\Bigr)^{\frac{p}{p-1}}  
\] 
yields 
\[ 
\|\xi\|_{L^{3,1}} \lesssim \Bigl(\frac{3(p-1)}{p-3}\Bigr)^{\frac{2}{3}} A^{\frac{p-3}{3(p-1)}} B^{\frac{2p}{3(p-1)}}, 
\] 
where we also used the fact that 
\[
\frac{3(p-1)}{2p}  \sim 1, \qquad  \Bigl( \frac{2p}{p-3} \Bigr)^{\frac{p-3}{3(p-1)}}  \sim 1, 
\] 
as $3<p\le \infty$. Combining this with \eqref{eq:Danchin_est} and noting that $3(p-1)\lesssim p$, we finish the proof.
\end{proof}

The next estimate can be seen as an $L^p$ extension of Feng--\v{S}ver\'{a}k inequality \cite[(1.23)]{FeSv}, where they establish the case $p=\infty$. 

\begin{lemma} \label{lem:Lp_FeSv} 
Let $3<p\le \infty$. Assume that \[ \xi \in L^1\cap L^{p} (\mathbb{R}^3), \qquad r^2\xi \in  L^1(\mathbb{R}^3), \] and $u=(u^r,u^z) = \left(\mathcal{K}_r\bigl(\xi\bigr), \mathcal{K}_z\bigl(\xi\bigr)\right)$ be the velocity field recovered via the axisymmetric Biot--Savart law \eqref{eq:u^r}--\eqref{eq:u^z}.
Then 
\begin{equation} \label{eq:FeSv_new}
 \left\|\mathcal{K}_z (\xi) \right\|_{L^{\infty}(\mathbb{R}^3)}, \, \left\|\mathcal{K}_r (\xi) \right\|_{L^{\infty}(\mathbb{R}^3)} \le C \Bigl( \frac{p}{p-3} \Bigr)^{\frac{1}{2}} \left\| \xi \right\|^{\frac{p-3}{4(p-1)}}_{L^1(\mathbb{R}^3)} \left\| \xi \right\|^{\frac{p}{2(p-1)}}_{L^{p}(\mathbb{R}^3)} \left\| r^2 \xi \right\|_{L^1(\mathbb{R}^3)}^{\frac{1}{4}},
\end{equation}
where $C>0$ is an absolute constant.
\end{lemma}

We follow the same strategy as in \cite{FeSv}: use the corresponding Biot--Savart expressions and the properties of the functions $F$, $-F'$, and $F^{*}$.

\begin{proof}[Proof of Lemma~\ref{lem:Lp_FeSv}]
The scaling and translation invariance reduce the problem to proving it only for $u (1,0)$, i.e., 
\begin{equation*} 
 \left|u^r (1,0) \right|, \,  \left|u^z (1,0) \right| \lesssim \Bigl( \frac{p}{p-3} \Bigr)^{\frac{1}{2}} \left\| \xi \right\|^{\frac{p-3}{4(p-1)}}_{L^1(\mathbb{R}^3)} \left\| \xi \right\|^{\frac{p}{2(p-1)}}_{L^{p}(\mathbb{R}^3)} \left\| r^2 \xi \right\|_{L^1(\mathbb{R}^3)}^{\frac{1}{4}}.
\end{equation*}
For convenience, let us denote $S=\sqrt{(1-\overline{r})^2+\overline{z}^2}$ and $\overline{S}=\sqrt{(1+\overline{r})^2+\overline{z}^2}$. Below, unless otherwise stated, all norms are understood to be taken over $\mathbb{R}^3$.

By applying the comparison indentities \eqref{eq:F_com} into \eqref{eq:u^r} and \eqref{eq:u^z}, we obtain 
\[
|u^r(1,0)| \lesssim \iint_{\Pi} \frac{|\overline{z}|}{\overline{r}^{1/2}} \left[ - F'\Bigl( \frac{S^2}{\overline{r}} \Bigr) \right]  |\overline{\omega}| \, d\overline{r} d\overline{z} \lesssim \iint_{\Pi} \frac{\overline{r}^{2}}{S\overline{S}^3} \, |\overline{\omega}| \, d\overline{r} d\overline{z}
\]
and 
\begin{align*}
|u^z(1,0)| &\lesssim \iint_{\Pi} \left[ \overline{r}^{1/2} F^{*} \Bigl( \frac{S^2}{\overline{r}} \Bigr)  + \frac{|1-\overline{r}|}{\overline{r}^{1/2}}  \left( -F'\Bigl( \frac{S^2}{\overline{r}} \Bigr)\right)  \right] |\overline{\omega}| \, d\overline{r} d\overline{z} \\ 
&\lesssim \iint_{\Pi} \frac{\overline{r}^2}{\overline{S}^3} \left[ \log \Bigl(2+\frac{\overline{r}}{S^2} \Bigr) + \frac{1}{S} \right] |\overline{\omega}| \, d\overline{r} d\overline{z},
\end{align*}
where $\overline{\omega}$ stands for $\omega (\overline{r},\overline{z})$. So it suffices to prove 
\begin{equation}  \label{eq:FeSv_1}
\iint_{\Pi} \frac{\overline{r}^2}{\overline{S}^3} \left[ \log \Bigl(2+\frac{\overline{r}}{S^2} \Bigr) + \frac{1}{S} \right] |\overline{\omega}| \, d\overline{r} d\overline{z} \lesssim C \left\| \xi \right\|^{\frac{p-3}{4(p-1)}}_{L^1} \left\| \xi \right\|^{\frac{p}{2(p-1)}}_{L^{p}} \left\| r^2 \xi \right\|_{L^1}^{\frac{1}{4}},
\end{equation}
since this already includes the integrand of $|u^r(1,0)|$. 

To prove \eqref{eq:FeSv_1}, we need to split the integral into the \textit{near-field} and \textit{far-field} regimes:  
\begin{align*}
\iint_{\Pi} \frac{\overline{r}^2}{\overline{S}^3} \left[ \log \Bigl(2+\frac{\overline{r}}{S^2} \Bigr) + \frac{1}{S} \right] |\overline{\omega}| \, d\overline{r} d\overline{z} = I_1+&I_2 := \iint_{B_{1/2}(1,0)} \frac{\overline{r}^2}{\overline{S}^3} \left[ \log \Bigl(2+\frac{\overline{r}}{S^2} \Bigr) + \frac{1}{S} \right] |\overline{\omega}| \, d\overline{r} d\overline{z}  \\
&+ \iint_{\Pi\setminus B_{1/2}(1,0)} \frac{\overline{r}^2}{\overline{S}^3} \left[ \log \Bigl(2+\frac{\overline{r}}{S^2} \Bigr) + \frac{1}{S} \right] |\overline{\omega}| \, d\overline{r} d\overline{z}. 
\end{align*}
Below, we show that both integrals are bounded by the right-hand side of \eqref{eq:FeSv_1}.

\medskip 

\noindent \textbf{Near-field regime: estimating $I_1$.} On $B_{1/2}(1,0)$, since $\overline{r}\sim 1$ and $\overline{S} \sim 1$, we have 
\[
\frac{\overline{r}^2}{\overline{S}^3} \left[ \log \Bigl(2+\frac{\overline{r}}{S^2} \Bigr) + \frac{1}{S} \right] \lesssim \frac{1}{S}.
\]
So, applying H\"{o}lder's inequality gives
\[
I_1 \lesssim \iint_{B_{1/2}(1,0)}  \frac{|\overline{\omega}|}{S} \, d\overline{r} d\overline{z} \lesssim \left( \iint_{B_{1/2}(1,0)} \frac{|\overline{\xi}|}{S^{4/3}} \, \overline{r}d\overline{r} d\overline{z}   \right)^{\frac{3}{4}} \|r^2\xi\|_{L^1}^{\frac{1}{4}} . 
\]
Noting that the axisymmetric extension of $S^{-4/3} \textbf{1}_{B_{1/2}(1,0)}$ belongs to $L^{\frac{3}{2},\infty} (\mathbb{R}^3)$, which is the dual to $L^{3,1}(\mathbb{R}^3)$, we also use \eqref{eq:interpolation} to obtain
\[
I_1 \lesssim \|\xi \|_{L^{3,1}}^{\frac{3}{4}} \|r^2\xi\|_{L^1}^{\frac{1}{4}} \lesssim \Bigl( \frac{p}{p-3} \Bigr)^{\frac{1}{2}} \left\| \xi \right\|_{L^1}^{\frac{p-3}{4(p-1)}} \left\| \xi \right\|_{L^p}^{\frac{p}{2(p-1)}}   \|r^2\xi\|_{L^1}^{\frac{1}{4}}.
\]

\medskip 

\noindent \textbf{Far-field regime: estimating $I_2$.} On $\Pi\setminus B_{1/2}(1,0)$, we have $S\ge \frac{1}{2}$ and $S^2\gtrsim \overline{r}$. Therefore, 
\[ 
\frac{\overline{r}^2}{\overline{S}^3} \left[ \log \Bigl(2+\frac{\overline{r}}{S^2} \Bigr) + \frac{1}{S} \right] \lesssim \frac{\overline{r}^2}{\overline{S}^3}.
\]
Substituting this into $I_2$ and applying H\"{o}lder's inequality again, we derive
\[
I_2 \lesssim \iint_{\Pi \setminus B_{1/2}(1,0)} \frac{\overline{r}^2}{\overline{S}^3} |\overline{\omega}|\, d\overline{r} d\overline{z} \le \left( \iint_{\Pi \setminus B_{1/2}(1,0)} \frac{\overline{r}^2}{\overline{S}^4} |\overline{\xi}|\, \overline{r}d\overline{r} d\overline{z}  \right)^{\frac{3}{4}}  \|r^2 \xi\|_{L^1}^{\frac{1}{4}}.
\]
Since $0\le \overline{r} \le \overline{S}$, we ensure that $\overline{r}^2 \overline{S}^{-4} \le \overline{S}^{-2} \le (\overline{r}^2+\overline{z}^2)^{-1}$, whose axisymmetric extension is in $L^{\frac{3}{2},\infty} (\mathbb{R}^3)$. Again, using H\"{o}lder's inequality for Lorentz spaces and \eqref{eq:interpolation}, we obtain
\[
I_2 \lesssim \|\xi\|_{L^{3,1}}^{\frac{3}{4}} \|r^2\xi\|_{L^1}^{\frac{1}{4}} \lesssim \Bigl( \frac{p}{p-3} \Bigr)^{\frac{1}{2}} \left\| \xi \right\|_{L^1}^{\frac{p-3}{4(p-1)}} \left\| \xi \right\|_{L^p}^{\frac{p}{2(p-1)}}   \|r^2\xi\|_{L^1}^{\frac{1}{4}}.
\]  
With this, we complete our proof.
\end{proof}

\subsection{An approximate differentiable translation} \label{subsec:dif_translation}
The orbital stability result, Theorem~\ref{thm:stability}, provides very limited information about the translation function $\tau(t)$. Although the location estimate from \cite{ChJ_fil}, recalled in Remark~\ref{rmk:location_tau}, controls the difference $|\tau (t)-Wt|$ by a quantity growing at most linearly in time, it does not imply differentiability of $\tau$. Here, we want to construct an approximate translation $q(t)$, which is differentiable in time and satisfies
\[
|q(t) - \tau(t)| \ll 1, \qquad |q'(t) - W|\ll 1.
\]
For the Lamb dipole, a similar approximate translation was constructed in \cite[Subsection 3.2]{JYZ25}. 

In general, the center of mass in the $z$-direction is defined by $\iint_{\Pi} z\omega \, drdz$. However, if $\omega$ be a vorticity solution satisfying the hypotheses and orbital closeness in Theorem~\ref{thm:stability}, then this center may lie away from the core of $\omega(\cdot,t)$ at large times, due to the filamentation (see \cite{ChJ_fil}). We therefore introduce a truncated center of mass. Namely, we consider a smooth, odd, non-decreasing function $g:\mathbb{R}\to \mathbb{R}$ satisfying  
\[
g(z):= \begin{cases}
z, \quad &|z| \le 2, \\
3, \quad &z\ge 3, \\
-3, \quad &z\le -3,
\end{cases} \qquad 0\le g'(z) \le 3,
\]
and use this function to define our translation $q(t)$ implicitly by
\begin{equation} \label{eq:q_t}
\iint_{\Pi} g(z-q(t)) \omega (r,z,t) \, drdz = 0.
\end{equation} 
The existence, uniqueness, and differentiability of such $q(t)$ can be established when $\varepsilon$ is sufficiently small.

\begin{proposition} \label{prop:qt}
Let $3<p\le \infty$ and $M>0$. For any fixed $\varepsilon_0 \in (0,1]$, the following holds: 
\begin{itemize}
\item[$(a)$] For any $\varepsilon \in (0,\varepsilon_0]$, let us consider initial data $\xi_0=\omega_0/r$ satisfying $\|\xi_0\|_{L^p}\le M$ and the hypotheses of Theorem~\ref{thm:stability} with some $\delta(\varepsilon)>0$, such that the global-in-time solution $\xi(\cdot, t)$ satisfies the orbital closeness estimate 
\begin{equation}  \label{eq:stability}
\| \xi(\cdot,t) - \xi_H^{\tau(t)}\|_{L^1\cap L^2(\mathbb{R}^3)} + \| r^2(\xi(\cdot,t) - \xi_H^{\tau(t)})\|_{L^1(\mathbb{R}^3)} \le \varepsilon \quad \text{for all } t\ge 0,
\end{equation}
for some translation $\tau(t)$ with $\tau (0) = 0$. Then the corresponding vorticity $\omega(\cdot,t)$ admits a unique differentiable function $q:[0,\infty) \to \mathbb{R}$  that satisfies \eqref{eq:q_t} for all $t\ge 0$.

\item[$(b)$]  Moreover, for this function $q$, we have
\begin{equation} \label{eq:qt_est1}
|q(t)-\tau (t)| \le \varepsilon \qquad \text{for all } t\ge 0
\end{equation}
and 
\begin{equation} \label{eq:qt_est2}
|q'(t)-W| \le C_1\varepsilon^{\frac{p-2}{2(p-1)}}  \qquad \text{for all } t\ge 0,
\end{equation}
where $C_1>0$ depends only on $p$ and $M$.
\end{itemize}
\end{proposition}

Here, we keep $\varepsilon_0$ in the statement, as it will be chosen sufficiently small later. Moreover, $M>0$ can also be fixed as an absolute constant (say $M=3$), so $C_1>0$ depends only on $p$.

For the proof of the main result \eqref{eq:exp_lb}, our construction later gives an initial datum satisfying $\omega_0/r \in L^p$ for every $1\le p < \infty$. So we can apply the above proposition for a single fixed exponent $3<p<\infty$ (say $p=4$). However, to derive the fixed $3<p<\infty$ lower bound, as in \eqref{eq:exp_lb1}, one needs to apply the proposition for the same exponent $p$. 


\begin{proof}
$(a)$ Let us define 
\[
H(t,q):= \iint_{\Pi} g(z-q) \omega (r,z,t) \,drdz,
\]
so that $H\in C_t^1 C_q^{\infty}$. By the dominated convergence theorem, we obtain 
\[
\lim_{q\to +\infty} H(t,q) = -3m_0<0, \qquad \lim_{q\to -\infty} H(t,q) = 3m_0>0,
\]
where $m_0:=\iint_{\Pi} \omega_0 \, drdz$ is the vorticity total mass. By the continuity of $H$, for each $t$ there must be some $q(t) \in \mathbb{R}$ such that $H(t,q(t)) = 0$. This shows the existence of such $q(t)$.

For the uniqueness, since $g'\ge 0$ and $\omega \ge 0$, we first note that
\[
\partial_q H(t,q) = - \iint_{\Pi} g'(z-q) \omega(r,z,t) \, drdz \le 0,
\] 
which means, for each given $t$, $H(t,q)$ is non-increasing in $q$. However, this is not enough to conclude the uniqueness of $q(t)$ yet.
We therefore localize $q(t)$ near $\tau(t)$. In general, for any $q$ satisfying $|q - \tau (t)| \le 1$, one has
\begin{align*}
\iint_{\Pi} g(z-q) \xi_H^{\tau(t)} (r,z) \, rdrdz &= \iint_{\Pi} (z-q) \xi_H^{\tau(t)} (r,z) \, rdrdz \\
&= (\tau (t)-q) \iint_{\Pi}  \xi_H^{\tau(t)} (r,z) \, rdrdz = \frac{2}{3}(\tau (t)-q).
\end{align*}
Here, since $\xi_H = \textbf{1}_B$, we used the fact that the integrand is supported on $|z-\tau (t)| \le 1$, which implies \[ |z-q| \le |z-\tau (t)| + |\tau(t)-q| \le 2, \] and therefore $g(z-q)=z-q$. Moreover, the second equality uses the symmetry about $z=\tau(t)$. Combining the above with $L^1$ closeness in \eqref{eq:stability} now gives
\[
\left| H(t,q) - \iint_{\Pi} g(z-q) \xi_H^{\tau(t)} (r,z) \, rdrdz \right| \le \frac{3 \varepsilon}{2\pi},
\] 
and
\[
\frac{2}{3}(\tau(t)-q) - \frac{3\varepsilon}{2\pi} \le H(t,q) \le \frac{2}{3}(\tau(t)-q) + \frac{3\varepsilon}{2\pi}
\]
for any $q$ satisfying $|q-\tau(t)|\le 1$, as we assumed initially. 

Since $\varepsilon_0\le 1$, for any $\varepsilon \in (0,\varepsilon_0]$ we ensure that \[ \tau(t)- 1 \le \tau(t) - \varepsilon < \tau(t) + \varepsilon \le \tau(t) + 1, \] and substituting $q=\tau(t)\pm \varepsilon$ yields
\[
H(t, \tau(t)-\varepsilon) \ge \frac{\varepsilon}{6} >0, \qquad H(t, \tau(t)+\varepsilon) \le -\frac{\varepsilon}{6} < 0.
\]
Thus, by the monotonicity of $H(t,q)$ in $q$, any solution $q(t)$ of $H(t,q)=0$ must lie in the interval $(\tau(t)-\varepsilon, \tau(t)+\varepsilon)$. On the other hand, for each $q\in (\tau(t)-\varepsilon, \tau(t)+\varepsilon)$, we already have $|q-\tau(t)| \le 1$, so the above support argument implies
\begin{align*}
\partial_q H(t,q) &= - \iint_{\Pi} g'(z-q) \omega(r,z,t) \, drdz \\
&= \iint_{\Pi} g'(z-q) \left(\xi_H^{\tau(t)}(r,z) - \xi(r,z,t)\right) \, rdrdz - \iint_{\Pi} g'(z-q) \xi_H^{\tau(t)} (r,z)\, drdz \\
&\le \frac{3\varepsilon}{2\pi} - \frac{2}{3} < -\frac{1}{6}.
\end{align*}
Hence $H(t,q)$ is strictly decreasing on $(\tau(t)-\varepsilon, \tau(t)+\varepsilon)$, which concludes $H(t,q)=0$ has exactly one root $q(t)$, and this $q(t)$ must satisfy
\begin{equation} \label{eq:qt_est3}
q(t) \in (\tau(t)-\varepsilon, \tau(t)+\varepsilon).
\end{equation}

To show the differentiability of $q$, we may use the implicit function theorem. Indeed, as $\partial_q H(t,q(t)) < -\frac{1}{6}$, by the implicit function theorem, we get $q\in C^1$. Then, by differentiating $H(t,q(t)) = 0$, we find
\begin{equation} \label{eq:qt_der}
q'(t) = - \frac{\partial_t H(t,q(t))}{\partial_q H(t,q(t))},
\end{equation}
where the denominator is strictly negative.

\medskip 

$(b)$ Note that the above \eqref{eq:qt_est3} already implies \eqref{eq:qt_est1}. It remains to prove the estimate \eqref{eq:qt_est2}. From \eqref{eq:qt_der}, we can write
\begin{equation} \label{eq:qt_der2}
q'(t) -W = \frac{\iint_{\Pi} g'(z-q(t)) \left(u^z(r,z,t)-W\right) \omega(r,z,t) \, drdz}{\iint_{\Pi} g'(z-q(t)) \omega(r,z,t)\, drdz},
\end{equation}
where the denominator is strictly positive; in fact, it is greater than $1/6$, since $-\partial_q H(t,q(t)) > \frac{1}{6}$.

A direct computation and the support argument with $|q(t) - \tau(t)| \le 1$ gives
\begin{equation} \label{eq:H_cancel}
\iint_{\Pi} g'(z-q(t)) \left(u^{z,\tau(t)}_H(r,z) -W\right) \xi_H^{\tau(t)}(r,z)\, rdrdz = 0.
\end{equation}
Indeed, on the support of $\xi_H^{\tau(t)}$, we have $|z-\tau(t)|\le 1$ which yields $|z-q(t)| \le 2$. Therefore, $g'(z-q(t)) = 1$ and the above identity is equivalent to 
\[
\iint_{r^2+z^2 \le 1} \left( u^z_H(r,z) - W \right) \, rdrdz = 0.
\]
Substituting $u^z_H (r,z) = \frac{W}{2} (5-6r^2-3z^2)$, this now follows from $\int_0^{\sqrt{1-z^2}} (1-2r^2 - z^2)rdr = 0$.

Subtracting the identity \eqref{eq:H_cancel} from the numerator of \eqref{eq:qt_der2}, and using $0\le g'\le 3$ with the fact that $-\partial_q H(t,q(t)) > \frac{1}{6}$, we obtain
\begin{equation} \label{eq:qt_est4}
|q'(t)-W| \lesssim m_0 \bigl\|u^z(\cdot,t) - u^{z,\tau(t)}_H \bigr\|_{L^{\infty}} + \bigl\|u^{z,\tau(t)}_H - W\bigr\|_{L^{\infty}} \bigl\|\xi(\cdot,t) - \xi_H^{\tau(t)} \bigr\|_{L^1}.  
\end{equation}
Noting that $\|u^z_H - W\|_{L^{\infty}} = \frac{1}{5}$ (the maximum attained at the center), we apply the $L^1$ closeness in \eqref{eq:stability} to bound the second term by 
\[
\|u^{z,\tau(t)}_H - W\|_{L^{\infty}} \|\xi(\cdot,t) - \xi_H^{\tau(t)}\|_{L^1} \le \frac{\varepsilon}{5}.
\]
For the first term, we apply the $L^p$ version Feng--\v{S}ver\'{a}k estimate in \eqref{eq:FeSv_new}, together with \eqref{eq:stability},
\begin{align*}
\|u^z(\cdot,t) - u^{z,\tau(t)}_H\|_{L^{\infty}} &\lesssim  \Bigl( \frac{p}{p-3} \Bigr)^{\frac{1}{2}} \left\| \xi (\cdot,t) - \xi_H^{\tau(t)} \right\|^{\frac{p-3}{4(p-1)}}_{L^1} \left\| \xi (\cdot,t) - \xi_H^{\tau(t)} \right\|^{\frac{p}{2(p-1)}}_{L^{p}} \left\| r^2 \bigl(\xi (\cdot,t) - \xi_H^{\tau(t)}\bigr) \right\|_{L^1}^{\frac{1}{4}} \\
&\lesssim \Bigl( \frac{p}{p-3} \Bigr)^{\frac{1}{2}} \varepsilon^{\frac{p-2}{2(p-1)}} \bigl( A_p + \|\xi_H\|_{L^p} \bigr)^{\frac{p}{2(p-1)}},
\end{align*}
where $A_p=\|\omega_0/r\|_{L^p}$. Noting that $3<p\le \infty$, we have \[ \|\xi_H\|_{L^p} = (4\pi/3)^{1/p} < (4\pi/3)^{1/3} \] and $\frac{1}{2}\le \frac{p}{2(p-1)}<\frac{3}{4}$, so we can formulate the above estimate as 
\begin{equation} \label{eq:u^z_est_closeness}
\|u^z(t) - u^{z,\tau(t)}_H\|_{L^{\infty}} \lesssim \Bigl( \frac{p}{p-3} \Bigr)^{\frac{1}{2}} \varepsilon^{\frac{p-2}{2(p-1)}} \bigl( 1 + A_p \bigr)^{\frac{p}{2(p-1)}}.
\end{equation}

Finally, substituting these estimates into \eqref{eq:qt_est4}, we arrive at
\[
|q'(t)-W| \lesssim m_0 \Bigl( \frac{p}{p-3} \Bigr)^{\frac{1}{2}}\varepsilon^{\frac{p-2}{2(p-1)}} \bigl( 1 + A_p \bigr)^{\frac{p}{2(p-1)}} + \frac{\varepsilon}{5}.
\]
Since $m_0\le \frac{2}{3}+\varepsilon<\frac{5}{3}$ (as $0<\varepsilon\le 1$), $\frac{1}{4}<\frac{p-2}{2(p-1)}\le \frac{1}{2}$, and $\frac{p}{p-3} \ge 1$, the second term can be absorbed into the first. Also, noting that $A_p\le M$, we obtain
\begin{equation} \label{eq:q_est5}
|q'(t)-W| \le C\Bigl( \frac{p}{p-3} \Bigr)^{\frac{1}{2}}\varepsilon^{\frac{p-2}{2(p-1)}} \bigl( 1 + M \bigr)^{\frac{p}{2(p-1)}},
\end{equation}
with some absolute $C>0$, thereby concluding \eqref{eq:qt_est2} with  \[ C_1:=C \Bigl( \frac{p}{p-3} \Bigr)^{\frac{1}{2}} (1+M)^{\frac{p}{2(p-1)}}. \]
\end{proof}

As a direct consequence of the above proposition, we record the stability bounds with $q(t)$, replacing $\tau(t)$. Applying the triangle inequality with the estimates \eqref{eq:stability}--\eqref{eq:qt_est1} and Lemma~\ref{lem:elem} yields
\begin{align} \label{eq:L^1_qt}
\begin{split}
\|\xi(\cdot,t) - \xi_H^{q(t)}\|_{L^1(\mathbb{R}^3)} + \|r^2(\xi(\cdot,t) - \xi_H^{q(t)})\|_{L^1(\mathbb{R}^3)}  &\le \varepsilon + 2 \|\xi_H^{\tau(t)} - \xi_H^{q(t)}\|_{L^1(\mathbb{R}^3)}  \\
&\le \varepsilon + 4\pi |q(t)-\tau(t)| \\
&\le (4\pi +1)\varepsilon.
\end{split}
\end{align}
We may also include the $L^2$ closeness with $\sqrt{\varepsilon}$, however the above $L^1$ and radial moment closeness suffice for our needs in the next subsection.

\subsection{Construction}
We work under the assumptions of Proposition~\ref{prop:qt}. For now, we let $3<p \le \infty$ (although we later assume $3<p <\infty$), $M>0$, and $\varepsilon_0\in (0,1]$. By a small $\varepsilon>0$, we mean $\varepsilon \in (0,\varepsilon_0]$, and we always consider initial data $\xi_0=\omega_0/r$ satisfying $\|\xi_0\|_{L^p}\le M$ and the assumptions of Theorem~\ref{thm:stability} with the corresponding $\delta(\varepsilon)>0$, so that the orbital closeness estimate \eqref{eq:stability} holds for the solution $\xi(\cdot,t)$. The orbital translation is denoted by $\tau(t)$ and it satisfies $\tau(0)=0$, whereas $q(t)$ denotes the unique differentiable translation obtained through the proposition. 

Before proceeding with the construction, let us derive several comparison estimates.

\begin{lemma} \label{lem:vel_est}
Under the assumptions of Proposition~\ref{prop:qt}, for the corresponding velocity components, we have
\begin{equation} \label{eq:u^r_closeness}
\Bigl\|\frac{u^r(\cdot,t)}{r} - \frac{u^{r,q(t)}_H}{r}\Bigr\|_{L^{\infty}} \le C\Bigl(\frac{p}{p-3}\Bigr)^{\frac{2}{3}} \varepsilon^{\frac{p-3}{3(p-1)}} \bigl( 1+M \bigr)^{\frac{2p}{3(p-1)}},
\end{equation}
and
\begin{equation} \label{eq:u^z_closeness}
\|u^z(\cdot,t) - u^{z,q(t)}_H\|_{L^{\infty}} \le C \Bigl( \frac{p}{p-3} \Bigr)^{\frac{1}{2}} \varepsilon^{\frac{p-2}{2(p-1)}} \bigl( 1+M \bigr)^{\frac{p}{2(p-1)}},
\end{equation}
where, in both estimates, $C>0$ is an absolute constant.
\end{lemma}

Since $3<p\le \infty$, all the exponents  are strictly positive and bounded; only $p/(p-3)$ may blow up when $p\to 3$, but once we fix $p$, this coefficient can be treated as a constant depending on $p$.

\begin{proof}
For $u^r/r$, we simply substitute \eqref{eq:L^1_qt} into \eqref{eq:u^r_Danchin} and obtain
\begin{align*}
\left\|\frac{u^r(\cdot,t)}{r} - \frac{u^{r,q(t)}_H}{r}\right\|_{L^{\infty}} &\lesssim \Bigl(\frac{p}{p-3}\Bigr)^{\frac{2}{3}} \left\| \xi (\cdot,t) - \xi_H^{q(t)} \right\|^{\frac{p-3}{3(p-1)}}_{L^1} \left\| \xi (\cdot,t) - \xi_H^{q(t)} \right\|^{\frac{2p}{3(p-1)}}_{L^p} \\
&\le \Bigl(\frac{p}{p-3}\Bigr)^{\frac{2}{3}} \left( (4\pi+1)\varepsilon \right)^{\frac{p-3}{3(p-1)}} \bigl( A_p + \|\xi_H\|_{L^p} \bigr)^{\frac{2p}{3(p-1)}} \\
&\lesssim \Bigl(\frac{p}{p-3}\Bigr)^{\frac{2}{3}} \varepsilon^{\frac{p-3}{3(p-1)}} \bigl( 1+A_p \bigr)^{\frac{2p}{3(p-1)}}.
\end{align*}
For $u^z$, we use \eqref{eq:L^1_qt} in \eqref{eq:FeSv_new} and derive
\begin{align*}
\|u^z(\cdot,t) - u^{z,q(t)}_H\|_{L^{\infty}} &\lesssim \Bigl( \frac{p}{p-3} \Bigr)^{\frac{1}{2}} \left\| \xi (\cdot,t) - \xi_H^{q(t)} \right\|^{\frac{p-3}{4(p-1)}}_{L^1} \left\| \xi (\cdot,t) - \xi_H^{q(t)} \right\|^{\frac{p}{2(p-1)}}_{L^{p}} \left\| r^2 \bigl(\xi (\cdot,t) - \xi_H^{q(t)}\bigr) \right\|_{L^1}^{\frac{1}{4}} \\
&\le  \Bigl( \frac{p}{p-3} \Bigr)^{\frac{1}{2}} \left((4\pi +1)\varepsilon\right)^{\frac{p-2}{2(p-1)}} \bigl( A_p + \|\xi_H\|_{L^p} \bigr)^{\frac{p}{2(p-1)}}\\
&\lesssim \Bigl( \frac{p}{p-3} \Bigr)^{\frac{1}{2}} \varepsilon^{\frac{p-2}{2(p-1)}} \bigl( 1+A_p \bigr)^{\frac{p}{2(p-1)}}.
\end{align*}
In both, $A_p$ denotes $\|\xi_0\|_{L^p}$.
Since $A_p\le M$, we conclude the desired estimates.
\end{proof}

At the front pole $N(0,1)$, we recall that 
\[
\lim_{r\to 0} \frac{u^r_H}{r}(r,1) = \frac{1}{5}, \qquad u_H^z (0,1) = W \quad \text{with} \quad \partial_z u_H^z (0,1) = -3W,
\]
where $W=\frac{2}{15}$. These values lead to the following lemma.

\begin{lemma} \label{lem:vel_est2}
Let $0<h<\frac{1}{10}$ and $\rho >0$ satisfy $h=4\rho^2$. Define the following neighbourhood of the front pole $N(0,1)$,
\[
\mathcal{S}_{\rho,h} := \{ (r,s) \, : \, 0\le r \le \rho, \, \, 1-h \le s \le 1+h \}.
\]
Then, for all $(r,s) \in \mathcal{S}_{\rho,h}$, 
\begin{equation} \label{eq:u^r_local}
\Bigl| \frac{u^r_H(r,s)}{r} - \frac{1}{5} \Bigr| \le 2h.
\end{equation}
Moreover, for every $0\le r\le \rho$,
\begin{align} \label{eq:u^z_local}
u^z_H(r,1-h) -W \ge \frac{h}{10}, \qquad u^z_H(r,1+h) - W \le -\frac{h}{10}.
\end{align}
\end{lemma}


\begin{proof}
Both $u^r_H$ and $u^z_H$ have explicit expressions given by \eqref{eq:u^r_H} and \eqref{eq:u^z_H}, respectively. We first estimate $u^r_H/r$, considering the following cases:
\begin{itemize}
\item If $r^2+s^2\le 1$, then 
\[
\Bigl| \frac{u_H^r(r,s)}{r} - \frac{1}{5} \Bigr| = \frac{|s-1|}{5} \le \frac{h}{5}.
\]

\item If $r^2+s^2>1$, then 
\begin{align*}
\Bigl| \frac{u_H^r(r,s)}{r} - \frac{1}{5} \Bigr| &= \Bigl| \frac{s}{5(r^2+s^2)^{5/2}} - \frac{1}{5} \Bigr| \le \frac{|s-1|}{5(r^2+s^2)^{5/2}} + \frac{(r^2+s^2)^{5/2}-1}{5(r^2+s^2)^{5/2}} \\
&\le \frac{h}{5} + \frac{r^2+s^2-1}{2(r^2+s^2)} \le \frac{h}{5} + \frac{\rho^2}{2} + \frac{h(s+1)}{2(r^2+s^2)} \le \frac{6h}{5}+\frac{\rho^2}{2}.
\end{align*}
\end{itemize}
Since $\rho^2=h/4$, in either case, our desired estimate \eqref{eq:u^r_local} follows.

Now for $u_H^z$, on the axis, we have
\[
u^z_H(0,s) - W = \begin{cases} \displaystyle \frac{1-|s|^2}{5}, \quad &\text{if } \, |s|\le 1 \\[6pt]
\displaystyle \frac{2(1-|s|^3)}{15|s|^3}, \quad &\text{if } \, |s|>1  \end{cases}
\]
and substituting $s=1\pm h$ yields
\[
u^z_H(0,1-h) - W = \frac{2h-h^2}{5} \ge \frac{h}{5}, 
\]
\[
u^z_H(0,1+h) - W = -\frac{2h(3+3h+h^2)}{15(1+h)^3} \le - \frac{4h}{15(1+h)} \le - \frac{h}{5}.
\]
In fact, $h<\frac{1}{3}$ suffices for both inequalities. Moreover, away from $r^2+s^2=1$, we have
\[
\partial_r u^z_H (r,s) = \begin{cases}
\displaystyle -\frac{4r}{5}, \quad &\text{if } \, r^2+s^2 < 1 \\[6pt]
\displaystyle -\frac{r(4s^2-r^2)}{5(r^2+s^2)^{7/2}}, \quad &\text{if } \, r^2+s^2 >1
\end{cases}
\]
implying
\[
\bigl|\partial_r u^z_H (r,s) \bigr| \le \frac{4r}{5}
\]
almost everywhere. Since $u^z_H$ is continuous and piecewise smooth, this further gives  
\[
\bigl| u^z_H(r,s) - u^z_H(0,s) \bigr| \le \int_0^r \frac{4r_1}{5} \, dr_1 = \frac{2r^2}{5} \le \frac{2 \rho^2}{5}
\]
for $(r,s)\in \mathcal{S}_{\rho,h}$. In particular, for $s=1\pm h$, 
\[
u^z_H(r,1-h) \ge u^z_H(0,1-h) - \frac{2\rho^2}{5} \ge W +\frac{h}{5} - \frac{2\rho^2}{5},
\]
\[
u^z_H(r,1+h) \le u^z_H(0,1+h) + \frac{2\rho^2}{5} \le W - \frac{h}{5} + \frac{2\rho^2}{5}.
\]
As $h=4\rho^2$, these inequalities imply \eqref{eq:u^z_local}.
\end{proof}

This lemma and the above pole identities remain valid under translations. In particular, for the Hill's vortex translated by $q(t)$, the front pole moves to $N(0,q(t)+1)$, by setting $s=z-q(t)$, the same estimates holds for $u^{r,q(t)}_H/r$ and $u^{z,q(t)}_H$ on the translated neighbourhood
\[
\mathcal{S}_{\rho,h}^{q(t)} := \{ (r,z) \, : \, 0\le r \le \rho, \, \, q(t)+1-h \le z \le q(t)+1+h \}.
\]


We are now ready to prove our main theorem.

\begin{proof}[Proof of Theorem~\ref{thm:exp_lb}]
Let $3<p<\infty$. Lemma~\ref{lem:vel_est} and its estimates \eqref{eq:u^r_closeness}--\eqref{eq:u^z_closeness} imply
\[
\Bigl\|\frac{u^r(\cdot,t)}{r} - \frac{u^{r,q(t)}_H}{r}\Bigr\|_{L^{\infty}} \le B_1 \varepsilon^{\frac{p-3}{3(p-1)}} \quad \text{and} \quad 
\|u^z(\cdot,t) - u^{z,q(t)}_H\|_{L^{\infty}} \le B_2 \varepsilon^{\frac{p-2}{2(p-1)}},
\]
where 
\[
B_1:= C \Bigl(\frac{p}{p-3}\Bigr)^{\frac{2}{3}} \bigl( 1+M \bigr)^{\frac{2p}{3(p-1)}} \quad \text{and} \quad B_2 := C \Bigl( \frac{p}{p-3} \Bigr)^{\frac{1}{2}} \bigl( 1+M \bigr)^{\frac{p}{2(p-1)}}.
\]
Here, $C>0$ is an absolute constant, and without loss of generality, we may assume $C\ge 1$. Later, during the construction, $M$ will be chosen as an absolute constant (say $M=3$). So we may assume $B_1\ge 1$ and $B_2\ge 1$ are constants depending only on $p$.   

Combining these estimates with  Lemma~\ref{lem:vel_est2} (\eqref{eq:u^r_local}--\eqref{eq:u^z_local}) in the moving neighbourhood $\mathcal{S}_{\rho,h}^{q(t)}$, we find the following bounds.


\begin{enumerate}
\item \noindent \textbf{Positive radial stretching.}
For any $(r,z)\in \mathcal{S}_{\rho,h}^{q(t)}$, we have
\begin{align*}
\Bigl| \frac{u^r(r,z,t)}{r} - \frac{1}{5} \Bigr| &\le \Bigl|\frac{u^r(r,z,t)}{r} - \frac{u^{r,q(t)}_H(r,z)}{r}\Bigr| + \Bigl| \frac{u^{r,q(t)}_H(r,z)}{r} - \frac{1}{5} \Bigr| \le B_1 \varepsilon^{\frac{p-3}{3(p-1)}} + 2h.
\end{align*}
Consequently, 
\begin{equation} \label{eq:main_u^r}
\frac{u^r(r,z,t)}{r} \ge \frac{1}{5} - B_1\varepsilon^{\frac{p-3}{3(p-1)}} - 2h \qquad \text{for all } \, (r,z)\in \mathcal{S}_{\rho,h}^{q(t)}. 
\end{equation}
We already have the global upper bound on $u^r/r$ due to \cite{Danchin07}, recalled in \eqref{eq:Danchin_est}. Choosing  $h>0$ and $\varepsilon>0$ sufficiently small, \eqref{eq:main_u^r} now gives a positive uniform lower bound for $u^r/r$ in $\mathcal{S}_{\rho,h}^{q(t)}$.

\item \noindent \textbf{Inward flux on the axial boundaries.}
Denoting the axial boundaries of $\mathcal{S}_{\rho,h}^{q(t)}$ by 
\[ 
z_{\pm}(t):=q(t)+1 \pm h, 
\] 
 for every $0\le r \le \rho$, we derive
\begin{align*}
u^z(r,z_{-}(t),t) -W &\ge u^{z,q(t)}_H (r,z_{-}(t)) - W - B_2\varepsilon^{\frac{p-2}{2(p-1)}} \ge \frac{h}{10} - B_2\varepsilon^{\frac{p-2}{2(p-1)}}, \\
u^z(r,z_{+}(t),t) -W &\le u^{z,q(t)}_H (r,z_{+}(t)) - W + B_2\varepsilon^{\frac{p-2}{2(p-1)}} \le -\frac{h}{10} + B_2\varepsilon^{\frac{p-2}{2(p-1)}}.
\end{align*}
Using \eqref{eq:qt_est2}, we further obtain
\begin{align} \label{eq:main_u^z}
\begin{split}
u^z(r,z_{-}(t),t) -q'(t) &\ge \frac{h}{10} - (B_2+C_1)\varepsilon^{\frac{p-2}{2(p-1)}}, \\
u^z(r,z_{+}(t),t) -q'(t) &\le -\frac{h}{10} + (B_2+C_1)\varepsilon^{\frac{p-2}{2(p-1)}}.
\end{split}
\end{align}
Here, by \eqref{eq:q_est5}, we have $C_1=C\bigl( \frac{p}{p-3} \bigr)^{\frac{1}{2}}(1+M)^{\frac{p}{2(p-1)}}$ for some absolute constant $C>0$. Hence $B_2$ and $C_1$ are similar constants, depending only on $p$, once we fix $M>0$. 
\end{enumerate}


The rest of the proof is divided into three steps.

\smallskip 

\noindent \textbf{Step 1: Choice of parameters.} 
We fix $M=3$, and this will be justified later. Let us take $0<h<\frac{1}{10}$, and set $\rho=\sqrt{h/4}$ as in Lemma~\ref{lem:vel_est2}. We choose a sufficiently small $\varepsilon_0\in (0, 1]$, depending only on $p$ and the above fixed $h$, so that
\begin{equation} \label{eq:choice_eps}
B_1\varepsilon_0^{\frac{p-3}{3(p-1)}} \le \frac{1}{10} - h, \qquad (B_2+C_1)\varepsilon_0^{\frac{p-2}{2(p-1)}} \le \frac{h}{20}. 
\end{equation}
Indeed, it is possible to choose such $\varepsilon_0$, since $p>3$. The dependence on $p$ comes from $B_1$, $B_2$, $C_1$, and the exponents. There is a dependence on $M$ as well, but we have already fixed $M=3$.

With these choices, \eqref{eq:main_u^r} now gives 
\begin{equation} \label{eq:conc1}
\frac{u^r(r,z,t)}{r} \ge \frac{1}{10} - h>0 \qquad \text{for all } \, (r,z)\in \mathcal{S}_{\rho,h}^{q(t)},
\end{equation}
and \eqref{eq:main_u^z} gives
\begin{align} \label{eq:conc2}
\begin{split}
u^z(r,z_{-}(t),t) -q'(t) \ge \frac{h}{20}>0, \qquad u^z(r,z_{+}(t),t) -q'(t) \le -\frac{h}{20}<0.
\end{split}
\end{align}
As these estimates hold for all $t\ge 0$, the flow points strictly inward on both axial boundaries $z_{\pm}(t)$, and radial stretching is positive throughout $\mathcal{S}_{\rho,h}^{q(t)}$. Thus, particles can leave the region only through $r=\rho$.

Moreover, noting that $B_2\ge 1$ in \eqref{eq:choice_eps}, we get $\varepsilon_0 \le h/20$. Putting $\tau(0)=0$ in \eqref{eq:qt_est1},
\[
|q(0)| \le \varepsilon_0 \le \frac{h}{20},
\]
which implies \[  q(0)+1-h < 1-\frac{h}{2} < 1+ \frac{h}{2} < q(0)+1+h. \] In other words, the neighbourhood $\mathcal{S}_{\rho, h/2}$ of the north pole $N(0,1)$ completely lies inside $\mathcal{S}_{\rho,h}^{q(0)}$.

\smallskip 

\noindent \textbf{Step 2: An initial datum with a suitable profile.} We choose our initial datum as a small perturbation of Hill's vortex. The perturbation is determined by a prescribed profile $\Phi$ for the relative vorticity and a region $D_{\delta}$ near the front pole $N(0,1)$ within $\{0\le r \le 1\}$. 

For $\delta \in (0,\frac{h}{2})$, let us choose $D_{\delta}$ with
\[
D_{\delta} \cap \{r\le \rho\} \subset \mathcal{S}_{\rho,h/2} \subset \mathcal{S}_{\rho,h}^{q(0)},
\]
and take $\xi_0:= \xi_H + \xi_{\Phi,\delta}$, where 
\begin{equation} \label{eq:per_int1}
\xi_{\Phi,\delta} (r,z) = \Phi \bigl(\log \tfrac{1}{r}\bigr)\, \text{ on } D_{\delta} \cap \{r>0\} \quad \text{and} \quad \xi_{\Phi,\delta} (r,z)=0 \, \text{ elsewhere}.
\end{equation}
Here, $\Phi:[0,\infty) \to [0,\infty)$ is a continuous, non-decreasing function with $\Phi(0)=1$. In particular, for every $1\le q<\infty$,
\begin{equation} \label{eq:per}
\|\xi_{\Phi,\delta}\|^q_{L^q(\mathbb{R}^3)} = 2\pi \iint_{D_{\delta}} \Phi(\log \tfrac{1}{r})^q r\, drdz,
\end{equation}
and we want this norm to be finite.

To establish the estimate \eqref{eq:exp_lb1} in Remark~\ref{rmk:exp_lb}, it would be enough to consider $\mathcal{S}_{1,\delta} := \{(r,z) \, : \, 0\le r \le 1, \,1-\delta \le z \le 1+\delta\}$ as our $D_{\delta}$. Indeed, one can simply choose an $L^p$ profile, that is, $\Phi \in L^p(e^{-2s}ds)$ with $\Phi \not\in L^q(e^{-2s}ds)$ for every $q>p$, and proceed as follows.  

For the main estimate \eqref{eq:exp_lb}, we need the initial relative vorticity to be in every $L^p$ with $1\le p < \infty$.
We take the following cusp-shaped region 
\begin{equation} \label{eq:per_int2}
D_{\delta}:=\mathcal{C}_{1,\delta} = \{(r,z) \, : \, 0\le r \le 1, \, |z-1| \le \delta e^{-1/r} \}.
\end{equation}
Indeed, $\mathcal{C}_{1,\delta}\subset \mathcal{S}_{1,\delta}$, and its intersection with $\{r\le \rho\}$ lies in $\mathcal{S}_{\rho,h/2}$. Choosing the profile function 
\begin{equation} \label{eq:per_int3}
\Phi(s) = e^{s/2},
\end{equation}
we obtain $\xi_{\Phi,\delta} (r,z) = r^{-1/2}$ on $\mathcal{C}_{1,\delta}\cap \{r>0\}$ and $\xi_{\Phi,\delta} (r,z) =0$ elsewhere. Clearly, $\xi_{\Phi,\delta}\not\in L^{\infty}$, and therefore $\xi_0 \not\in L^{\infty}$. However, for every $1\le q<\infty$,
\[
\|\xi_{\Phi,\delta}\|_{L^q(\mathbb{R}^3)}^q = 2\pi \int_0^{1}\int_{1-\delta e^{-1/r}}^{1+\delta e^{-1/r}} r^{1-\frac{q}{2}} e^{-\frac{1}{r}} \, dr = 4\pi \delta \int_1^{\infty} s^{\frac{q}{2}-3} e^{-s} \, ds < 4\pi \delta \, \Gamma\Bigl( \frac{q}{2} \Bigr)<\infty,
\]
and $\xi_{\Phi,\delta} \in L^q(\mathbb{R}^3)$, as well as $\xi_0 \in L^q(\mathbb{R}^3)$. Here, $\Gamma$ denotes the standard Gamma function, that is, $\Gamma (l) := \int_0^{\infty} s^{l-1} e^{-s} \, ds$ for $l>0$. Moreover, $\omega_{\Phi,\delta}$ equals $r^{1/2}$ on $\mathcal{C}_{\delta}$ and vanishes elsewhere. So $\omega_{\Phi,\delta}$ (as well as $\omega_0$) is bounded, i.e., belongs to $L^{\infty}$. It is also clear that $\omega_0$ is non-negative and compactly supported. Hence, choosing $\xi_0:= \xi_H + \xi_{\Phi,\delta}$, where $\xi_{\Phi,\delta}$ is given by \eqref{eq:per_int1} with \eqref{eq:per_int2}--\eqref{eq:per_int3}, we obtain $\omega_0=r\xi_0$ satisfying the assumptions of the main theorem.

We set $p=4$ in Proposition~\ref{prop:qt}, as well as in Theorem~\ref{thm:stability}. For the above initial datum, noting that $\delta<h/2<1/20$, we derive
\begin{equation} \label{eq:per3}
A_{4} = \|\xi_0\|_{L^4(\mathbb{R}^4)} \le \|\xi_H\|_{L^4(\mathbb{R}^3)} + \|\xi_{\Phi,\delta}\|_{L^4(\mathbb{R}^3)} < (4\pi/3)^{1/4} + (4\pi \delta \Gamma (2))^{1/4} < 3 = M,
\end{equation}
and this justifies our earlier choice of $M=3$. Moreover, using $\delta<1/20$ again, with the fact that $r\le 1$ in the support of $\xi_{\Phi,\delta}$, 
\begin{equation} \label{eq:per4}
\| \xi_0 - \xi_{H}\|_{L^1\cap L^2 (\mathbb{R}^3)} + \| r^2(\xi_0 - \xi_{H})\|_{L^1(\mathbb{R}^3)} \le 8\pi \delta \Gamma \bigl(\tfrac{1}{2}\bigr) + (4\pi \delta \Gamma (1))^{1/2} < 20\sqrt{\delta}.
\end{equation}
So, choosing $\delta\in (0,\frac{h}{2})$ sufficiently small, we can ensure the initial closeness  in Theorem~\ref{thm:stability}. 

\smallskip 

\noindent \textbf{Step 3: Exponential growth.} 
Let us recall the order of parameter choices. We simply take $M=3$ and $p=4$. For any fixed $0<h<\frac{1}{10}$, we set $\rho=\sqrt{h/4}$ and choose $\varepsilon_0\in (0,1]$, depending only on $h$, so that \eqref{eq:choice_eps} holds. Taking any $\varepsilon \in (0,\varepsilon_0]$, let $\delta(\varepsilon)>0$ be the corresponding parameter describing the initial closeness in the stability result, i.e., Theorem~\ref{thm:stability}. Finally, we choose $\delta \in (0,\frac{h}{2})$ satisfying $20\sqrt{\delta} \le \delta(\varepsilon)$.

With the above choices, our initial datum $\xi_0$ satisfies the initial closeness required by Theorem~\ref{thm:stability}. As a result, the orbital closeness estimate \eqref{eq:stability_m} must hold for all $t\ge 0$, with that chosen $\varepsilon\in (0,\varepsilon_0]$ and some translation function $\tau$. We consequently apply Proposition~\ref{prop:qt}, with $M=3$ and $p=4$, to obtain the differentiable translation function $q(t)$, and the subsequent comparisons must hold. In particular, we arrive at the conclusions \eqref{eq:conc1}--\eqref{eq:conc2}, namely, for all time, the flow points inward on the axial boundaries of $S_{\rho,h}^{q(t)}$, while $u^r/r$ remains bounded below by $\frac{1}{10}-h$ throughout the region. In other words, the particles move toward $r=\rho$ as long as they are in the moving region.

Let $t$ be any observation time. By the flow map ODE, we know that particle trajectory $(r(s),z(s))$, starting from $(r_0,z_0)\in S_{\rho,\delta}$ with $r_0>0$, must satisfy
\begin{equation} \label{eq:per5}
r(t) = r_0 \exp\left( \int_0^{t} \frac{u^r(r(s),z(s),s)}{r(s)}\, ds \right).
\end{equation}
We have the following bounds:
\begin{itemize}
\item Using $\|\xi_0\|_{L^4(\mathbb{R}^3)} <3$ and $\|\xi_0\|_{L^1} < 4\pi/3 + 4\pi \delta \Gamma \bigl(\tfrac{1}{2}\bigr)<7$, the inequality \eqref{eq:u^r_Danchin} with $p=4$ implies 
\[
\left\|\frac{u^r(\cdot,t)}{r}\right\|_{L^{\infty}} \le C4^{\frac{2}{3}} \left\| \xi_0 \right\|_{L^1(\mathbb{R}^3)}^{1/9} \left\| \xi_0 \right\|_{L^4(\mathbb{R}^3)}^{8/9} < 12C=: \kappa,
\] 
where $\kappa>0$ is an absolute constant. Substituting this into \eqref{eq:per5},
\[
r(t) \le r_0 e^{\kappa t} \qquad \text{for all }\, t\ge 0,
\]
which means the particle cannot cross $r=\rho$ too early. Namely, every particle with $r_0< \rho e^{-\kappa t}$ does not reach $r=\rho$ before time $t$.

\item Assuming the particle remains in the moving region $S_{\rho,h}^{q(t)}$ during $[0,t]$, we can substitute \eqref{eq:conc1} into \eqref{eq:per5} and obtain
\begin{equation} \label{eq:der6}
r(t) \ge r_0 \, e^{\lambda t}, \qquad \text{where } \, \lambda:=\frac{1}{10}-h>0.
\end{equation}
So, the particle cannot stay in $S_{\rho,h}^{q(t)}$ forever; it must cross $r=\rho$ at some finite time. In particular, any particle with $r_0 > \rho e^{-\lambda t}$ reaches $r=\rho$ for the first time, before time $t$. 
\end{itemize}

Take the segment $\ell:= \{ (r_0,1) \, : \,  \rho e^{-\kappa t} \le r_0 \le \rho e^{-\lambda t} \} $ which belongs to $\mathcal{C}_{\rho,\delta}:=\mathcal{C}_{1,\delta}\cap \{r\le \rho\}$, and therefore, lies in $S_{\rho, h}^{q(0)}$. For each $(r_0,1)\in \ell$, let $T(r_0)$ be the first time the particle trajectory starting from $(r_0,1)$ reaches $r=\rho$. From the above bounds, we clearly have \[ T(\rho e^{-\kappa t}) \ge t, \qquad T(\rho e^{-\lambda t}) \le t. \] That is, during $[0,t]$, the trajectory starting from the left endpoint remains in $S_{\rho,h}^{q(s)}$ for all $s\in [0,t]$, whereas the trajectory starting from the right endpoint reaches $r=\rho$ by time $t$. Recall that the flow points strictly outward on the boundary $r=\rho$ of $S_{\rho,h}^{q(t)}$, so particles cannot re-enter the moving region through this boundary (this does not rule out re-entering through the axial boundaries $z_{\pm}(t)$). By the continuity of the flow map, we ensure the existence of a particle trajectory starting from some $(a,1) \in \ell$ that reaches $r=\rho$ for the first time at $t$. The conservation property of $\xi$ then yields
\[
\|\omega(\cdot,t)\|_{L^{\infty}} \ge \rho \, \xi_0(a,1) = \rho \, (\xi_{H}+\xi_{\Phi,\delta})(a,1) = \rho\, \xi_{\Phi,\delta}(a,1) = \rho \, \Phi\bigl( \log \tfrac{1}{a} \bigr).
\]
As $\Phi$ is non-decreasing, using $a \le \rho e^{-\lambda t}$ and $\rho = \sqrt{h/4}< 1$, we further obtain
\begin{equation}
\|\omega(\cdot,t)\|_{L^{\infty}} \ge \rho \, \Phi \bigl( \lambda t + \log \tfrac{1}{\rho} \bigr) \ge \rho \Phi(\lambda t).
\end{equation}
Noting that this holds for any observation time $t$, we conclude
\begin{equation} \label{eq:der7}
\|\omega(\cdot,t)\|_{L^{\infty}} \ge \rho \Phi(\lambda t) \qquad \text{for all } \, t\ge 0,
\end{equation}
consequently, with the choice \eqref{eq:per_int3} of the profile $\Phi$,  
\[
\|\omega(\cdot,t)\|_{L^{\infty}} \ge \rho e^{\lambda t/2} \qquad \text{for all } \, t\ge 0.
\]
Once we fix $h$ with $0<h<\frac{1}{10}$ (e.g., $h=\frac{1}{20}$), we obtain the exponential lower bound estimate \eqref{eq:exp_lb} with absolute constants
\[
c_1=\rho=\sqrt{\frac{h}{4}}>0  \quad\text{and}\quad  c_0= \frac{\lambda}{2} = \frac{1}{2}\Bigl(\frac{1}{10}-h\Bigr)>0,
\]
which completes our proof.
\end{proof}

The same argument also yields the bound stated in Remark~\ref{rmk:exp_lb}. To construct an initial datum with $L^p$ specific relative vorticity, we fix $3<p<\infty$ and take $D_{\delta} :=S_{1,\delta}$. 
The change of variables in \eqref{eq:per} then gives 
\[
\|\xi_{\Phi,\delta}\|_{L^q(\mathbb{R}^3)}^q = 4\pi \delta \int_0^{\infty} \Phi(s)^q e^{-2s} \, ds = 4\pi \delta \|\Phi\|_{L^q(e^{-2s}ds)}^q.
\]
For example, choosing 
\begin{equation} 
\Phi (s) = \left(\frac{e^{2s}}{1+s^2}\right)^{1/p}, 
\end{equation}
we see that $\Phi \in L^p(e^{-2s}ds)$ but $\Phi \not\in L^q(e^{-2s}ds)$ for every $q>p$. At the end, we arrive at \eqref{eq:der7}, which gives 
\[
\|\omega(\cdot,t)\|_{L^{\infty}} \ge \rho \left( \frac{e^{2\lambda t}}{1+(\lambda t)^2}\right)^{1/p} \ge \rho \, e^{\lambda t/p} \qquad \text{for all } \, t\ge 0,
\]
thereby proving \eqref{eq:exp_lb1} with $c_0=\rho$ and $c_1=\lambda$.


\section{Exponential gradient growth for smooth solutions} \label{sec:gradient}

Let us derive the gradient growth result in Theorem~\ref{thm:gradient_growth}. As noted earlier, this can be seen as a consequence of the previous mechanism, and the growth itself happens on the axis near the moving front pole. 

Recall that, at the front pole $N(0,1)$ of Hill's vortex, we have
\[
\lim_{r\to 0} \frac{u^r_H}{r}(r,1) = \frac{1}{5}, \qquad u_H^z (0,1) = \frac{2}{15} \quad \text{with} \quad \partial_z u_H^z (0,1) = -\frac{2}{5},
\]
and these identities form the base for the estimates in Lemma~\ref{lem:vel_est2}. Namely, we have obtained some neighbourhood of $N$, where $u^r_H/r$ and $u^z_H$ remain close to the above values; resulting estimates were \eqref{eq:u^r_local}--\eqref{eq:u^z_local}. However, we have not really used the last one, the value of $\partial_z u^z_H$ at $N$, yet.

More generally, for axisymmetric flows without swirl, the symmetry axis $r=0$ is invariant under the flow. Assuming $\omega/r \in L^1 \cap L^p$ for some $p>3$, we immediately get that $u^r/r$ is uniformly bounded by Danchin's estimate \eqref{eq:Danchin_est}, and it has a certain H\"{o}lder continuity on the axis; see, for example, \cite[Lemma 6.1]{E26}. In particular, this ensures that $u^r/r$ is well-defined pointwisely on the axis, with its values given by the limit as $r\to 0^{+}$; simply written as $u^r/r(0,s)$. The incompressibility condition then yields
\begin{equation} \label{eq:grad}
\partial_z u^z (0,s) = -2 \left(\frac{u^r}{r} \right) (0,s) \qquad \text{for all } \, s\in \mathbb{R}.
\end{equation}
Using this, we can convert some of the estimates we have obtained for $u^r/r$ into corresponding estimates for $\partial_z u^z$ on the axis. 

\begin{proof}[Proof of Theorem~\ref{thm:gradient_growth}]
Taking $p=\infty$ and $M=1$, we work within the framework of Proposition~\ref{prop:qt} and derive the desired estimates before choosing an explicit datum. 
For each $\varepsilon \in (0,\varepsilon_0]$, with $\varepsilon_0 \in (0, 1]$ to be chosen later, we consider an initial datum $\xi_0$ satisfying $\|\xi_0\|_{L^{\infty}} \le 1$ and the hypotheses of Theorem~\ref{thm:stability} with associated $\delta(\varepsilon)>0$. Then, the corresponding solution $\xi(\cdot,t)$ satisfies the orbital closeness estimate \eqref{eq:stability_m} (i.e., \eqref{eq:stability}) for some translation function $\tau (t)$ with $\tau(0)=0$. Here, we may actually use the original formulation of the stability result \cite[Theorem 1.2]{Ch21}, since we are taking $p=\infty$. Finally, our proposition provides the differentiable translation $q(t)$, and the subsequent comparison estimates hold for such a solution. 

So, for such $\varepsilon$ and the corresponding $\xi$, combining \eqref{eq:grad} and \eqref{eq:u^r_Danchin} at $p=\infty$ yields
\[
\left\| \partial_z u^z (0,\cdot) \right\|_{L^{\infty}(\mathbb{R})}  = \left\| \partial_z u^z \right\|_{L^{\infty}(r=0)} \le C \|\xi \|_{L^1(\mathbb{R}^3)}^{1/3} \|\xi\|_{L^{\infty}(\mathbb{R}^3)}^{2/3},
\]
where $C>0$ is an absolute constant. As in \eqref{eq:u^r_closeness}, we further obtain
\begin{equation} \label{eq:grad1}
\left\| \partial_z u^z (0,\cdot, t) - \partial_z u^{z,q(t)}_H (0,\cdot) \right\|_{L^{\infty}(\mathbb{R})} \le  B_1 \varepsilon^{1/3}.
\end{equation}
Here, we may assume $B_1>1$ is an absolute constant as we have chosen $M=1$. 

Let $0<h<\frac{1}{10}$. We consider Lemma~\ref{lem:vel_est2} on the segment \[ L_h:= \{ (0,s) \, : \,  1-h \le s \le 1+h \}. \] In particular, the radial estimate \eqref{eq:u^r_local} together with \eqref{eq:grad} gives 
\begin{equation}
\left| \partial_z u^z_H (0,s) + \frac{2}{5} \right| \le 4h \qquad \text{for all } s\in L_h.
\end{equation}
Combining this with \eqref{eq:grad1}, we obtain
\begin{equation}
\partial_z u^z (0,s,t) \le \partial_z u^{z,q(t)}_H (0,s) + B_1 \varepsilon^{1/3} \le -\frac{2}{5} + 4h + B_1 \varepsilon^{1/3}
\end{equation}
for all $s\in L_h^{q(t)}:= \{(0,z) \, : \, q(t)+1-h\le z \le q(t)+1+h\}$. Moreover, \eqref{eq:u^z_local} gives 
\begin{equation}
u^z_H(0,1-h)-W \ge \frac{h}{10}, \qquad u^z_H(0,1+h)-W \le -\frac{h}{10}.
\end{equation}
As in \eqref{eq:main_u^z}, we then apply \eqref{eq:u^z_closeness} with $p=\infty$, following by \eqref{eq:qt_est2}, and obtain 
\begin{equation*}
u^z(0,z_{-}(t),t) - q'(t) \ge \frac{h}{10} - B_2\varepsilon^{1/3}, \qquad u^z(0,z_{+}(t),t) - q'(t) \le -\frac{h}{10} + B_2\varepsilon^{1/3},
\end{equation*}
for some absolute constant $B_2\ge 1$. Here, we denote $z_{\pm}(t):=q(t)+1\pm h$, which are endpoints of the segment $L_h^{q(t)}$. 

Choosing a sufficiently small $\varepsilon_0\in (0,1]$ such that
\begin{equation} \label{eq:grad_choice1}
B_1\varepsilon_0^{1/3} \le 3\Bigl( \frac{1}{10} - h \Bigr), \qquad B_2\varepsilon_0^{1/3} \le \frac{h}{20},
\end{equation}
we ensure that
\begin{equation} \label{eq:grad3}
\partial_z u^z (0,s,t) \le -\frac{1}{10} + h < 0 \qquad \text{for all } s\in L_h^{q(t)}
\end{equation}
and
\begin{equation} \label{eq:grad4}
u^z(0,z_{-}(t),t) - q'(t) \ge \frac{h}{20}>0, \qquad u^z(0,z_{+}(t),t) - q'(t) \le -\frac{h}{20}<0,
\end{equation}
Since $B_2\ge 1$, we additionally have $\varepsilon_0 \le \frac{h}{20}$, and \eqref{eq:qt_est1} yields
\[ 
|q(0)|\le \varepsilon_0 \le \frac{h}{20}.
\]
Hence 
\begin{equation} 
q(0) + 1 - h < 1 - \frac{h}{2} < 1+ \frac{h}{2} <q(0) + 1 + h,
\end{equation}
which means the fixed segment $L_{h/2}$ lies inside $L_{h}^{q(0)}$.



It is now time to choose a suitable initial datum. In general, it suffices to choose any smooth $\xi_0$ satisfying the hypotheses of Proposition~\ref{prop:qt} (including the orbital closeness estimate) and takings the values 
\begin{equation} \label{eq:grad5}
\xi_0(0,1-h/2) = 1, \qquad \xi_0 (0,1+h/2) = 0. 
\end{equation}
A more precise choice can be made as follows: taking a smooth, non-increasing function $\eta$ such that $\eta(s) = 1$ for $s\le -1$ and $\eta (s)=0$ for $s\ge 1$, we set 
\[
\xi_0(r,z):= \eta \Bigl( \frac{\sqrt{r^2+z^2}-1}{\delta} \Bigr),
\] 
where $\delta \in (0,\frac{h}{2})$ is subject to be chosen later.

With the above choice, we clearly have $0\le \xi_0 \le 1$, with $\xi_0 = 1$ on $B_{1-\delta}$ and $\xi_0=0$ on $\Pi\setminus B_{1+\delta}$. Although $\sqrt{r^2+z^2}$ is not differentiable at the origin, $\xi_0$ is smooth there as it is constant on $B_{1-\delta}$. Thus, $\xi_0$ is smooth and compactly supported. As a result, it generates a unique global solution $\xi(\cdot,t)$.

Noting that $\delta < \frac{h}{2} < \frac{1}{20}$ and the volume of the region $B_{1+\delta} \setminus B_{1-\delta}$ is less than $9\pi \delta$, we have
\[
\|\xi_0-\xi_H\|_{L^1} < 9 \pi \delta, \quad \|\xi_0-\xi_H\|_{L^2} < \sqrt{9 \pi \delta}, \quad \|r^2(\xi_0-\xi_H)\|_{L^1} < 9\pi \delta (1+\delta)^2,
\]
which yields
\[
\|\xi_0 - \xi_H\|_{L^1\cap L^2} + \|r^2(\xi_0-\xi_H)\|_{L^1} \le 30 \sqrt{\delta}.
\]
In fact, choosing $\delta \in (0,\frac{h}{2})$ sufficiently small so that $30\sqrt{\delta} \le \delta(\varepsilon)$, we obtain the initial closeness required by Theorem~\ref{thm:stability}. Consequently, Proposition~\ref{prop:qt} can be applied, and we eventually arrive at the above estimates \eqref{eq:grad3} and \eqref{eq:grad4}. Clearly, $\xi_0$ also satisfies \eqref{eq:grad5}.

Let $(0,z_1(t))$ and $(0,z_2(t))$ be the particle trajectories starting from $(0,1-h/2)$ and $(0,1+h/2)$, respectively. Indeed, both trajectories start in $L_h^{q(0)}$ and remain in $L_h^{q(t)}$ for all $t\ge 0$, since the flow points inward relative to the moving endpoints by \eqref{eq:grad4}.  
The flow map ODE implies
\[
z_2'(t)-z_1'(t) = u^z(0,z_2(t),t)-u^z(0,z_1(t),t) = \int_{z_1(t)}^{z_2(t)} \partial_z u^z (0,s,t) \, ds, 
\]
and using the fact that $[z_1(t),z_2(t)]\subset [q(t)+1-h,q(t)+1+h]$, we can apply \eqref{eq:grad3} to obtain 
\[
z_2'(t)-z_1'(t) \le -\lambda (z_2(t)-z_1(t)), \qquad \lambda:= \frac{1}{10}-h.
\]
This implies 
\[
|z_2(t)-z_1(t)| \le h e^{-\lambda t}.
\]
Since $\xi(0,z_1(t),t) = 1$ and $\xi(0,z_2(t),t) = 0$, we finally arrive at 
\[
\|\partial_z \xi(\cdot,t)\|_{L^{\infty}} \ge \frac{1}{h} e^{\lambda t} \qquad \text{for all } \, t\ge 0,
\]
which recovers the desired estimate with $c_3=\frac{1}{h}$ and $c_2 = \lambda = \frac{1}{10} -h$.
\end{proof}

\section*{Acknowledgements}
The author is grateful to In-Jee Jeong (KIAS) and Yao Yao (NUS) for many helpful discussions on this topic. The author also thanks Tao Zhou (NUS) for a useful discussion on the approximate translation function argument.

\section*{Use of AI tools}
This project, together with its companion paper \cite{E26}, was initiated in March 2026. The author developed the main growth mechanism, relying on the persistent radial stretching near the front pole of Hill's vortex, and the initial construction for each fixed $3<p<\infty$ (Remark~\ref{rmk:exp_lb}). To sharpen the distinction between bounded and unbounded relative vorticity, the author explored via OpenAI's ChatGPT whether exponential growth could hold for a single initial datum with relative vorticity in every finite $L^p$. The idea of shrinking the perturbation support toward the axis emerged during these discussions, which eventually led to the cusp-shaped region used in the proof of Theorem~\ref{thm:exp_lb}. ChatGPT also assisted in preparing Figure~\ref{fig1}. The manuscript is written by the author, who independently verified all mathematical arguments and takes full responsibility for the correctness of the proofs.


\begin{thebibliography}{10}

\bibitem{AW26}
\textsc{K.~Abe, K.~Woo}.
\newblock The {K}elvin--{H}icks formula from the energy--casimir principle.
\newblock arXiv:2611.32919, 2026.

\bibitem{AHK2010}
\textsc{H.~Abidi, T.~Hmidi, S.~Keraani}.
\newblock On the global well-posedness for the axisymmetric {E}uler equations.
\newblock {\em Math. Ann.}, 347(1):15--41, 2010.

\bibitem{AB26}
\textsc{L.~Alp\"{o}ge, T.~Buckmaster}.
\newblock Blowup for the {E}uler equations with smooth forcing.
\newblock preprint, 2026.

\bibitem{BCh2}
\textsc{J.~Bang, A.~Cheskidov}.
\newblock Sharp finite-time blow-up for unforced axisymmetric {E}uler without
  swirl via multiscale data.
\newblock arXiv:2611.18151, 2026.

\bibitem{BCh1}
\textsc{J.~Bang, A.~Cheskidov}.
\newblock Sharp ill-posedness of the {E}uler equations in {L}orentz spaces.
\newblock arXiv:2605.16502, 2026.

\bibitem{BKM84}
\textsc{J.~T. Beale, T.~Kato, A.~Majda}.
\newblock Remarks on the breakdown of smooth solutions for the 3-{D} {E}uler
  equations.
\newblock {\em Comm. Math. Phys.}, 94(1):61--66, 1984.

\bibitem{CFQ}
\textsc{D.~Cao, J.~Fan, G.~Qin}.
\newblock Linear growth of the vorticity maximum for axisymmetric {E}uler flows
  without swirl.
\newblock arXiv:2511.03171v4, 2006.

\bibitem{CFQ_grad26}
\textsc{D.~Cao, J.~Fan, G.~Qin}.
\newblock Growth of the vorticity gradient for the {E}uler equation on the
  sphere.
\newblock arXiv:2604.19358, 2026.

\bibitem{JChen1}
\textsc{J.~Chen}.
\newblock Asymptotically self-similar blowup for 3{D} incompressible {E}uler
  with ${C}^{1,1/3-}$ velocity {I}: ${C}^{\infty}$ 1{D} limiting profiles.
\newblock arXiv:2605.15149, 2026.

\bibitem{JChen2}
\textsc{J.~Chen}.
\newblock Asymptotically self-similar blowup for 3{D} incompressible {E}uler
  with ${C}^{1,1/3-}$ velocity {II}: 3{D} limiting profiles, blowup, and
  limiting behavior.
\newblock arXiv:2605.15130v2, 2026.

\bibitem{CH25}
\textsc{J.~Chen, T.~Y. Hou}.
\newblock Singularity formation in 3{D} {E}uler equations with smooth initial
  data and boundary.
\newblock {\em Proceedings of the National Academy of Sciences},
  122:e2500940122, 2025.

\bibitem{CZ26}
\textsc{X.~Chen, Z.~Zhang}.
\newblock Double exponential growth for the {E}uler equation on the whole
  plane.
\newblock arXiv:2611.11705, 2026.

\bibitem{Chs1}
\textsc{S.~Childress}.
\newblock On vortex stretching and the global regularity of {E}uler flows {I}.
  {A}xisymmetric flow without swirl.
\newblock \url{https://math.nyu.edu/~childres/cocpaperone.pdf}, 2006.

\bibitem{Chs2}
\textsc{S.~Childress}.
\newblock Growth of anti-parallel vorticity in {E}uler flows.
\newblock {\em Phys. D}, 237(14-17):1921--1925, 2008.

\bibitem{ChGil}
\textsc{S.~Childress, A.~D. Gilbert}.
\newblock Eroding dipoles and vorticity growth for {E}uler flows in
  $\mathbb{R}^3$: the hairpin geometry as a model for finite-time blowup.
\newblock {\em Fluid Dyn. Res.}, 50(1):011418, 2018.

\bibitem{ChGilV}
\textsc{S.~Childress, A.~D. Gilbert, P.~Valiant}.
\newblock Eroding dipoles and vorticity growth for {E}uler flows in
  $\mathbb{R}^3$: I. {A}xisymmetric flow without swirl.
\newblock {\em J. Fluid Mech.}, 805:1--30, 2016.

\bibitem{Ch21}
\textsc{K.~Choi}.
\newblock Stability of {H}ill's spherical vortex.
\newblock {\em Comm. Pure Appl. Math.}, 77:52--128, 2021.

\bibitem{ChJ_2Dfil}
\textsc{K.~Choi, I.-J. Jeong}.
\newblock Infinite growth in vorticity gradient of compactly supported planar
  vorticity near {L}amb dipole.
\newblock {\em Nonlinear Anal. Real World Appl.}, 65:103470, 2022.

\bibitem{ChJ_fil}
\textsc{K.~Choi, I.-J. Jeong}.
\newblock Filamentation near {H}ill’s vortex.
\newblock {\em Comm. PDE}, 48(1):54--85, 2023.

\bibitem{ChJ25}
\textsc{K.~Choi, I.-J. Jeong}.
\newblock On vortex stretching for anti-parallel axisymmetric flows.
\newblock {\em Amer. J. Math.}, 147(5):1251--1284, 2025.

\bibitem{CM23}
\textsc{D.~C\'{o}rdoba, L.~Mart\'{i}nez-Zoroa}.
\newblock Blow-up for the incompressible 3{D}-{E}uler equations with uniform
  ${C}^{1,1/2-\varepsilon} \cap {L}^2$ force.
\newblock arXiv:2309.08495, 2023.

\bibitem{CMZ}
\textsc{D.~C\'{o}rdoba, L.~Mart\'{i}nez-Zoroa, F.~Zheng}.
\newblock Finite time singularities to the 3{D} incompressible {E}uler
  equations for solutions in ${C}^{\infty}(\mathbb{R}^3\setminus \{0\})\cap
  {C}^{1,\alpha}\cap {L}^2$.
\newblock {\em Ann. PDE}, 11(2):19, 2025.

\bibitem{Danchin07}
\textsc{R.~Danchin}.
\newblock Axisymmetric incompressible flows with bounded vorticity.
\newblock {\em Uspekhi Mat. Nauk}, 62(3(375)):73--94, 2007.

\bibitem{DJMW26}
\textsc{M.~{del~Pino}, R.~Juneman, M.~Musso, J.~Wei}.
\newblock Colliding {E}uler vortex rings and optimal vorticity growth.
\newblock arXiv:2612.10609, 2026.

\bibitem{Do19}
\textsc{T.~Do}.
\newblock On vorticity gradient growth for the axisymmetric 3{D} {E}uler
  equations without swirl.
\newblock {\em Arch. Ration. Mech. Anal.}, 23(3):755--764, 2009.

\bibitem{DrEl_sum}
\textsc{T.~D. Drivas, T.~M. Elgindi}.
\newblock Singularity formation in the incompressible euler equation in finite
  and infinite time.
\newblock {\em EMS Surv. Math. Sci.}, 10(1):1--100, 2023.

\bibitem{E26}
\textsc{K.~Egamberganov}.
\newblock Vorticity growth beyond bounded relative vorticity for axisymmetric
  {E}uler flows without swirl.
\newblock arXiv:2610.26559, 2026.

\bibitem{EY25}
\textsc{K.~Egamberganov, Y.~Yao}.
\newblock Growth estimates for axisymmetric {E}uler equations without swirl.
\newblock arXiv:2512.13456, 2025.

\bibitem{El}
\textsc{T.~Elgindi}.
\newblock Finite-time singularity formation for ${C}^{1,\alpha}$ solutions to
  the incompressible {E}uler equations on $\mathbb{R}^3$.
\newblock {\em Ann. of Math. (2)}, 194(3):647--727, 2021.

\bibitem{ElGM}
\textsc{T.~Elgindi, T.-E. Ghoul, N.~Masmoudi}.
\newblock On the stability of self-similar blow-up for ${C}^{1,\alpha}$
  solutions to the incompressible {E}uler equations on $\mathbb{R}^3$.
\newblock {\em Camb. J. Math.}, 9(4):1035--1075, 2021.

\bibitem{FeSv}
\textsc{H.~Feng, V.~\v{S}ver\'{a}k}.
\newblock On the {C}auchy problem for axi-symmetric vortex rings.
\newblock {\em Arch. Ration. Mech. Anal.}, 215(1):89--123, 2015.

\bibitem{GMT}
\textsc{S.~Gustafson, E.~Miller, T.~P. Tsai}.
\newblock Growth rates for anti-parallel vortex tube {E}uler flows in three and
  higher dimensions.
\newblock {\em J. Math. Fluid Mech.}, 28(1):19, 2026.

\bibitem{Hill}
\textsc{M.~J.~M. Hill}.
\newblock On a spherical vortex.
\newblock {\em Philos. Trans. Roy. Soc. London Ser. A}, 185:213--245, 1894.

\bibitem{JYZ25}
\textsc{I.-J. Jeong, Y.~Yao, T.~Zhou}.
\newblock Superlinear gradient growth for 2{D} {E}uler equation without
  boundary.
\newblock arXiv:2507.15739, 2025.

\bibitem{KJ22}
\textsc{J.~Kim, I.-J. Jeong}.
\newblock A simple ill-posedness proof for incompressible {E}uler equations in
  critical {S}obolev spaces.
\newblock {\em J. Func. Anal.}, 283(10):109673, 2022.

\bibitem{Kis_sum}
\textsc{A.~Kiselev}.
\newblock {\em Small scales and singularity formation in fluid dynamics}.
\newblock Proceedings of the International Congress of Mathematicians---Rio de
  Janeiro 2018. Vol. III. Invited lectures. World Sci. Publ., Hackensack, NJ,
  2018.

\bibitem{KS14}
\textsc{A.~Kiselev, V.~\v{S}ver\'{a}k}.
\newblock Small scale creation for solutions of the incompressible
  two-dimensional {E}uler equation.
\newblock {\em Ann. of Math. (2)}, 180(3):1205--1220, 2014.

\bibitem{LJ25}
\textsc{D.~Lim, I.-J. Jeong}.
\newblock On the optimal rate of vortex stretching for axisymmetric {E}uler
  flows without swirl.
\newblock {\em Arch. Ration. Mech. Anal.}, 249(3):32, 2025.

\bibitem{M86}
\textsc{A.~Majda}.
\newblock Vorticity and the mathematical theory of incompressible fluid flow.
\newblock {\em Comm. Pure Appl. Math.}, 39(S1):S187--S220, 1986.

\bibitem{MB}
\textsc{A.~J. Majda, A.~L. Bertozzi}.
\newblock {\em Vorticity and Incompressible Flow}, volume~27 of {\em Cambridge
  Texts in Applied Mathematics}.
\newblock Cambridge University Press, Cambridge, 2002.

\bibitem{OAI26E}
\textsc{OpenAI}.
\newblock Finite time blowup for the {E}uler equation.
\newblock preprint, 2026.

\bibitem{S-R94}
\textsc{X.~{Saint~Raymond}}.
\newblock Remarks on axisymmetric solutions of the incompressible {E}uler
  system.
\newblock {\em Comm. Partial Differential Equations}, 19(1-2):321--334, 1994.

\bibitem{SWZ2}
\textsc{F.~Shao, D.~Wei, P.~Zhang, Z.~Zhang}.
\newblock Self-similar blow-up solutions of $d$-dimensional incompressible
  {E}uler equations with ${C}^{1,(1-2/d)-}$ velocity.
\newblock arXiv:2605.19716v2, 2026.

\bibitem{SWZ1}
\textsc{F.~Shao, D.~Wei, Z.~Zhang}.
\newblock Global regularity of axisymmetric {E}uler equations without swirl in
  higher dimensions.
\newblock {\em Acta Math. Sin. (Engl. Ser.)}, 42(3):663--679, 2026.

\bibitem{ShL92}
\textsc{K.~Shariff, A.~Leonard}.
\newblock Vortex rings.
\newblock {\em Annu. Rev. Fluid Mech}, 24:235--279, 1992.

\bibitem{ShYa94}
\textsc{T.~Shirota, T.~Yanagisawa}.
\newblock Note on global existence for axially symmetric solutions of the
  {E}uler system.
\newblock {\em Proc. Japan Acad. Ser. A Math. Sci.}, 70(10):299--304, 1994.

\bibitem{Shkoller}
\textsc{S.~Shkoller}.
\newblock Incompressible {E}uler blowup at the ${C}^{1,1/3}$ threshold.
\newblock arXiv:2603.10945v3, 2026.

\bibitem{UY68}
\textsc{M.~R. Ukhovskii, V.~I. Yudovich}.
\newblock Axially symmetric flows of ideal and viscous fluids filling the whole
  space.
\newblock {\em J. Appl. Math. Mech.}, 32:52--61, 1968.

\bibitem{Svnotes}
\textsc{V.~\v{S}ver\'{a}k}.
\newblock Selected topics in fluid mechanics.
\newblock
  \href{https://www-users.cse.umn.edu/~sverak/course-notes2011.pdf}{https://www-users.cse.umn.edu/~sverak/course-notes2011.pdf},
  2011.

\bibitem{Xu16}
\textsc{X.~Xu}.
\newblock Fast growth of the vorticity gradient in symmetric smooth domains for
  2{D} incompressible ideal flow.
\newblock {\em J. Math. Anal. Appl.}, 439(2):594--607, 2016.

\bibitem{Yud63}
\textsc{V.~I. Yudovich}.
\newblock Non-stationary flows of an ideal incompressible fluid.
\newblock {\em \v{Z}. Vy\v{c}isl. Mat i Mat. Fiz.}, 3:1032--1066, 1963.

\bibitem{Zl26}
\textsc{A.~Zlato\v{s}}.
\newblock Maximal double-exponential growth for the {E}uler equation on the
  half-plane.
\newblock {\em Invent. Math.}, 243(1):117--126, 2026.

\end{thebibliography}

\end{document}